\documentclass[11pt,reqno]{amsart}
\usepackage[margin=1.0in,headheight=15pt]{geometry}
\usepackage{amssymb,mathtools,microtype,xcolor}
\definecolor{ink}{RGB}{21,67,102}
\usepackage[colorlinks=true,allcolors=ink,hypertexnames=false]{hyperref}
\newtheorem{theorem}{Theorem}[section]
\newtheorem{corollary}[theorem]{Corollary}
\newtheorem{proposition}[theorem]{Proposition}
\newtheorem{lemma}[theorem]{Lemma}
\newcommand{\R}{\mathbb R}
\newcommand{\Q}{\mathbb Q}
\newcommand{\Z}{\mathbb Z}
\newcommand{\F}{\mathbb F}
\newcommand{\cR}{\mathcal R}
\newcommand{\cC}{\mathcal C}
\newcommand{\cT}{\mathcal T}
\newcommand{\cP}{\mathcal P}
\newcommand{\cB}{\mathcal B}
\newcommand{\cV}{\mathcal V}
\newcommand{\eps}{\varepsilon}
\newcommand{\ind}{\mathbf{1}}
\DeclareMathOperator{\supp}{supp}
\DeclareMathOperator{\rank}{rank}
\DeclareMathOperator{\Span}{span}
\DeclareMathOperator{\im}{im}
\newcommand{\norm}[1]{\lVert#1\rVert}
\numberwithin{equation}{section}
\allowdisplaybreaks[2]
\newcommand{\cL}{\mathcal L}
\newcommand{\cH}{\mathcal H}
\newcommand{\nc}{\operatorname{ncrk}}

\newcommand{\CC}{\mathbb C}
\title[Hankel ranks of algebraic digits]{Hankel ranks of algebraic digits and\\
multiplicative approximation at prescribed rank}
\author[Ziwei Hong]{Ziwei Hong\textsuperscript{1,*}}
\address{\llap{\textsuperscript{1}\enspace}School of Mathematics,
Renmin University of China, Beijing, China\newline
\hspace*{\parindent}School of Mathematics and Statistics,
University of New South Wales, Sydney, Australia}
\email{\href{mailto:hongziwei@live.com}{hongziwei@live.com}}
\thanks{\textsuperscript{*}Ziwei Hong is the corresponding author
(\href{mailto:hongziwei@live.com}{\texttt{hongziwei@live.com}}).}
\author[Mo Li]{Mo Li\textsuperscript{2}}
\address{\llap{\textsuperscript{2}\enspace}The Chinese University
of Hong Kong, Shenzhen, China}
\email{\href{mailto:limof1995@gmail.com}{limof1995@gmail.com}}
\date{}
\hypersetup{pdfauthor={Ziwei Hong and Mo Li},pdftitle={Hankel ranks of algebraic digits and multiplicative approximation at prescribed rank}}
\hypersetup{bookmarksnumbered=true,bookmarksopen=true,bookmarksopenlevel=1}
\newtheorem{introtheorem}{Theorem}

\makeatletter
\renewcommand{\subsection}{\@startsection{subsection}{2}%
  \z@{.7\linespacing\@plus.25\linespacing}{.28\linespacing}%
  {\normalfont\bfseries\raggedright}}
\makeatother
\begin{document}
\begin{abstract}
Let $A$ be an $s\times r$ matrix of real algebraic numbers in
$[0,1)$ and $D_\nu$ its matrix of $\nu$th digits in an integer
base $b\ge2$. We bound the rank of the block Hankel matrix
$(D_{u+a+1})_{0\le u<m,\,0\le a<h}$ from below by a minimum
over rational subspaces, with error $o(h+m)$ uniform in $b$.
Under a compatibility condition on the linear constraints
satisfied by the digits, this bound determines the leading
terms of the rank and of the recurrence order in each direction.

We determine the least multiplicative Diophantine exponent at
rank $k$ over a prescribed number field $K\subset\R$. If
$[K:\Q]>\max(r,s)$, every matrix attaining the minimum in both
orientations maximizes the arithmetic lower bound, which then
equals $\min\{rh,sm,k(h+m)\}$. The Hankel rank can be much larger.
For each fixed base $b$, all sufficiently large $n$ and every
$K$ of degree greater than $n$, we construct such a minimizer
of size $n\times n$ and rank $k=\lfloor\sqrt n\rfloor$.
On square truncations the arithmetic bound is $2kN$, whereas
the Hankel rank is $\gg_b nN$ for all sufficiently large $N$.
The factor of order $\sqrt n$ is sharp in this range.
\end{abstract}
\maketitle

\section{Introduction}\label{intro}

Let $A$ be an $s$ by $r$ matrix of real algebraic numbers in $[0,1)$.
For each integer $b\ge2$ write
\[
 A=\sum_{\nu\ge1}b^{-\nu}D_\nu,\qquad
 D_\nu=(d_{ij,\nu}),\qquad d_{ij,\nu}\in\{0,\ldots,b-1\},
\]
with terminating expansions whenever possible. How many
independent relations hold among translates of the digit
sequences? The tuples $x_0,\ldots,x_{h-1}\in\R^r$ satisfying
$\sum_{a=0}^{h-1}D_{u+a+1}x_a=0$ for $0\le u<m$ form the
kernel of the $sm$ by $rh$ block Hankel matrix
\[
 H_{m,h}=H_{m,h}(A;b)=(D_{u+a+1})_{0\le u<m,\,0\le a<h}.
\]
We study its rank over $\R$ as $h$ and $m$ grow.

A unimodular column operation can change the leading term of the
rank. In base two, take
\[
 C(Z)=\begin{pmatrix}
 Z^2&1&1&Z\\
 1&Z^2&1&Z\\
 1&1&Z^2&Z\\
 1&1&1&1
 \end{pmatrix},\qquad
 \alpha=\frac{\sqrt 2}{8},\qquad A_1=\alpha C(2).
\]
Write $u_1,\ldots,u_4$ for the columns of $A_1$ and replace
$u_1$ by $u_2$ to obtain $A_0$. Since $u_1+u_2+u_3=3u_4$, the
unimodular change $u_1\mapsto u_1+2u_2+u_3-3u_4$ also gives
$A_0$. The matrices differ in two entries and both have rank
three, yet
\[
 \rank H_{N,N}(A_0;2)=3N-o(N),\qquad
 \rank H_{N,N}(A_1;2)=4N-o(N).
\]
How much of the leading term of the Hankel rank is determined
by the intersections of the graph of $A$ with rational subspaces?
For both matrices the resulting arithmetic lower bound has
leading term $3N$. We shall see that the ratio of the Hankel
rank to this bound can be arbitrarily large even at a matrix
that maximizes the bound among matrices of its rank.

\subsection{A lower bound from the graph}
Put $E=\R^r$, $F=\R^s$ and $E_A(x,p)=Ax-p$. For $W\le E\oplus F$ let
\[
 D_W=\{x:(x,Ax)\in W\},\qquad G_W=E_A(W).
\]
Thus $D_W$ parametrizes the intersection with the graph and
$\dim G_W=\dim W-\dim D_W$. A subspace is rational if it has
a rational basis. We first state Theorem~\ref{rank} for full
prefixes.

\begin{introtheorem}[Full prefixes]\label{introfull}
For each fixed algebraic matrix $A$ as above,
\begin{equation}\label{rectintro}
 \rank H_{m,h}\ \ge\
 \underbrace{\min_{W\ {\rm rational}}
       \{h(r-\dim D_W)+m\dim G_W\}}_{\displaystyle\Psi_A(h,m)}
       -o(h+m)
\end{equation}
as $h+m\to\infty$, uniformly in $b$ and the aspect ratio.
\end{introtheorem}

Rational changes of basis on $E$ and $F$ permute the test
spaces and preserve both dimensions. Thus $\Psi_A$ is invariant
under these changes.

For an algebraic irrational $\alpha$, its graph is an
irrational line and $\Psi_\alpha(h,m)=\min(h,m)$. In the
example, conjugation in $\Q(\sqrt2)$ shows that a rational $W$
meets the graphs of $A_i$ and $-A_i$ in equal dimensions $x$.
The graphs meet in a line, so $\dim G_W=\dim W-x\ge x-1$.
Equality holds for the rational line $W=\ker A_i\oplus0$.
Hence $\Psi_{A_i}(N,N)=3N$ for both matrices. The repeated
column of $A_0$ gives the matching upper bound.

For $A_1$, multiplication by $2^j$ shifts the digits of $\alpha$
by $j$ places for $j=0,1,2$. Up to permutations,
$H_{N,N}(A_1;2)$ multiplies the vector polynomial
$\sum_{a=0}^{N-1}x_a Z^a$ by $C(Z)$, then applies
$H_{N,N+2}(\alpha;2)$ to each of the four coefficient lists.
The first map is injective since
\[
              \det C(Z)=(Z^2-1)^2(Z-1)(Z-2).
\]
The second has nullity $o(N)$ by the scalar case of
\eqref{rectintro}, proving the claims.

For $\rank A=k$ the choices $W=0$, $E\oplus F$ and $E\oplus0$ give
\begin{equation}\label{introcap}
                  \Psi_A(h,m)\le\min\{rh,sm,k(h+m)\}.
\end{equation}
When does equality hold for every $h,m$?

\subsection{Multiplicative approximation at prescribed rank}
The same dimensions enter the formula of Breuillard and
de Saxc\'e \cite[Theorem 13]{BS} for the multiplicative
Diophantine exponent. In their normalization $\omega^\times(A)$
is the supremum of the $w$ for which
\[
 \prod_{i=1}^s\|(Aq)_i\|_{\Z}
       \le\left(\prod_{j=1}^r\max(1,|q_j|)\right)^{-w}
\]
holds for infinitely many $q\in\Z^r\setminus\{0\}$, where
$\|\cdot\|_{\Z}$ denotes distance to the nearest integer.

Fix a number field $K\subset\R$ of degree $d$ and an integer
$1\le k\le\min(r,s)$. A rank-$k$ matrix $A$ with entries in
$K\cap(0,1)$ is a \emph{simultaneous minimizer} if $A$ and
$A^{\mathsf T}$ each minimize the exponent in their respective
dimensions at this rank over $K\cap(0,1)$.

\begin{introtheorem}[Prescribed field and rank]\label{introopt}
One has
\[
 \min_{\substack{A\in(K\cap(0,1))^{s\times r}\\ \rank A=k}}
 \omega^\times(A)=
 \begin{cases}
  \infty,&d\le r,\\[2pt]
  \displaystyle\max\left\{1,\frac{s(r-k)}{rk},\frac{s}{d-1}\right\},
       &d>r .
 \end{cases}
\]
A simultaneous minimizer exists. If $d>\max(r,s)$, every such
minimizer satisfies
\[
             \Psi_A(h,m)=\min\{rh,sm,k(h+m)\}
                    \qquad(h,m\ge0).
\]
\end{introtheorem}

If $d\le r$, the entries of each row together with $1$ are
rationally dependent. For $d>r$ the three lower bounds come
from the ambient space, the kernel of $A$ and a single column.
The issue is attainment in $K$. A metric result such as the
rank-one example following \cite[Theorem 7.1(a)]{KMW} need
not give any point in $K$.

Theorem~\ref{exponents} gives a simultaneous minimizer whose
entries each generate $K$. We may also require simultaneous
optimality for a prescribed finite list of rational compressions
and maximize the arithmetic bound for prescribed observation
spaces. Corollary~\ref{rectangular} gives the formula for $\Psi_A$.

\subsection{The gap at a simultaneous minimizer}
For $d>\max(r,s)$, Theorems~\ref{introfull} and~\ref{introopt}
give $\rank H_{m,h}=\min(rh,sm)-o(h+m)$ at every simultaneous
minimizer whenever $k(h+m)\ge\min(rh,sm)$. What happens when
the rank constraint gives the smallest of the three bounds?

To see why both exponents enter, take $r=s=n$, $d>n$ and
$2k<n$. Write $x=\dim D_W$, $y=\dim G_W$. In \eqref{BSform}
use $W$ for $A$ and $\{(-v,u):(u,v)\in W^\perp\}$ for
$A^{\mathsf T}$. At a simultaneous minimizer we obtain
\[
       (n-k)y\ge kx,\qquad (n-k)(n-x)\ge k(n-y).
\]
Adding yields $n-x+y\ge2k$, whence $\Psi_A(N,N)=2kN$. Put
\[
 G_b(A)=\liminf_{N\to\infty}\frac{\rank H_{N,N}(A;b)}{2kN}
\]
for fixed $A$. Both matrices in the example have a nonzero
rational kernel vector, hence infinite exponent. How large
can $G_b(A)$ be at a simultaneous minimizer?
The following is a special case of Theorem~\ref{framemain}.

\begin{introtheorem}[Fixed base]\label{introgap}
Fix an integer base $b\ge2$. If $\min\{k,n/k\}$ is sufficiently
large in terms of $b$, then for every number field $K\subset\R$
of degree $d>n$ there exists a matrix $A\in(K\cap(0,1))^{n\times n}$
of rank $k$ such that every entry generates $K$ and
\[
 \omega^\times(A)=\omega^\times(A^{\mathsf T})=\frac{n-k}{k},
 \qquad G_b(A)\gg_b\min\{k,n/k\}.
\]
\end{introtheorem}

For $k=\lfloor\sqrt n\rfloor$, Theorem~\ref{introgap} gives
$\rank H_{N,N}\gg_b nN$ for all sufficiently large $N$, even
though $\Psi_A(N,N)=2kN$. The dimension bound $G_b(A)\le n/(2k)$
makes the factor $\sqrt n$ sharp in order of magnitude. More
generally, it gives a matching upper bound up to a constant for
$k\ge\sqrt n$ in the stated range. For $k=o(\sqrt n)$ the
optimal order is unknown to us.

The factor $(Z-1)(Z-2)$ in $\det C(Z)$ suggests the construction.
In the first row of $A_1$ we have $4\alpha+\alpha+\alpha=3(2\alpha)$,
yet the corresponding difference of digit sums is
$d_{\nu+2}-3d_{\nu+1}+2d_\nu$, where $d_\nu$ are the binary
digits of $\alpha$. In base $b$ we use $(Z-1)(Z-b)$ on the
diagonals of square blocks. Off the diagonals, equal entries
cancel digit by digit in a weighted sum. Theorem~\ref{transfer}
gives conditions under which these equalities preserve both
minima.

\subsection{One matrix for several bases}
For $g$ blocks of order $M$, the weighted sum of the Hankel
submatrices splits into $M$ scalar problems of rank $N-o(N)$,
as for $C(Z)$. Hence $g\rank H_{N,N}\ge MN-o(N)$ and
$G_b(A)\ge M/(2gk)$. A factor of two requires $M\ge4gk$ by
this argument. With disjoint row sets and disjoint column sets
the cost is at least $4kg^2$ rows and as many columns.

At each off-diagonal position, equal entries partition the
blocks into classes of total weight zero. With two partitions
a strict gap requires at least $2(b+1)$ blocks. With arbitrary
partitions the minimum falls to $(2+o(1))\log b/\log\log b$
(Proposition~\ref{frametwoupper}, Lemma~\ref{arbitraryprice}
and Corollary~\ref{labelsharp}). Summing $4kg^2$ for
$2\le b\le B$ gives $(16+o(1))kB(\log B/\log\log B)^2$.
For $n=k^2$, Theorem~\ref{manyoptimal} gives one simultaneous
minimizer with $G_b(A)\ge2$ for $2\le b\le B$, where
\[
             B\sim\frac{k}{16}
                     \left(\frac{\log\log k}{\log k}\right)^2 .
\]
This endpoint is sharp for the guarantee $M/(2gk)$ when the
row sets are pairwise disjoint across all blocks and bases,
and likewise for the column sets. The actual ranks may be larger.

The partitions impose a homogeneous zero-one system on the
weights. We seek a solution of sum zero with $w_1=1$, $w_2=b$.
Taking $j_1=2$, $j_2=0$ and $j_e=1$ otherwise gives
\[
        \sum_e w_eZ^{j_e}=Z^2-(b+1)Z+b=(Z-1)(Z-b).
\]

The construction in Lemma~\ref{binarysystem} suffices for the
leading term of $B$. For a system of size $m$, the inverse
coordinate in Prajapati's theorem \cite[Theorem 5.2]{Prajapati}
gives an interval of values of $b$ longer by a factor
$2^{m/2+o(m)}$. We compare the two constructions in
Section~\ref{binaryweights} and use the longer interval for
the refined estimate \eqref{secondendpoint}.

\subsection{Recurrences in a given direction}
When digit constraints make \eqref{rectintro} sharp to first
order, we can count how many preceding blocks suffice to
predict a given combination of columns of the next block.

Fix nonnegative integer lengths $N_1,\ldots,N_s$ and put $N=\max_i N_i$.
For $0\ne v\in E$ let $L_b^{\rm aff}(v)$ be the least integer
$h\ge0$ for which some $w_0,\ldots,w_{h-1}\in E$ and $c\in F$ satisfy
\begin{equation}\label{rec}
 (D_{u+h+1}v)_i=c_i+\sum_{a=0}^{h-1}(D_{u+a+1}w_a)_i,
 \qquad 0\le u<N_i-h .
\end{equation}
The $w_a$ are common to all rows. Empty ranges impose no
conditions. Requiring $c=0$ gives $L_b^{\rm lin}(v)$.
For $*\in\{\mathrm{lin},\mathrm{aff}\}$ write $L_b^*(\mathrm{all})$
for the least $h$ that works for every $e_j$, with separate
coefficients. For finite sequences and matrix generating
polynomials see \cite{KY,SS}.

Under a hypothesis on every row submatrix with all columns
retained, \cite[Theorem 6.2]{JointSeven} gives the same leading
term $\Lambda$ in every direction, where
$\sum_i(N_i-\Lambda)_+=r\Lambda$. The triangular example in
\cite[Corollary 6.5]{JointSeven} separates directions for unequal
lengths. Even with equal lengths, directions of the same support
can have different orders. Take
\begin{equation}\label{cross}
 A=\begin{pmatrix}
 x&y&c_1\\ y&x&c_2\\ c_3&c_3&c_4\\ 0&0&c_5
 \end{pmatrix},
 \qquad x=z,\quad y=z^3,\quad c_i=z^{9\cdot 2^{i-1}},
 \quad z=2^{-1/288}.
\end{equation}
The first two columns of each $D_\nu$ differ by a multiple of
$(1,-1,0,0)^{\mathsf T}$. For $U=\R(1,-1,0)^{\mathsf T}$
and $N_i=N$ we obtain
\begin{equation}\label{crossorders}
 L_b^*(v)=
 \begin{cases}
 N/2+o(N), & 0\ne v\in U,\\
 3N/5+o(N), & v\notin U .
 \end{cases}
\end{equation}
Thus the sum and the difference of the first two columns have
different orders in every base.

\subsection{The subspaces that determine the order}
Fix a rational linear space $\cL\le\operatorname{Hom}(E,F)$.
Call a base admissible if
\begin{equation}\label{digits}
                   D_\nu\in\cL\qquad(\nu\ge1).
\end{equation}
Then $A\in\cL$. For example, zeros and equalities among entries
persist in every base. For $X\le E$ put
$\cL X=\Span\{Bx:B\in\cL,\ x\in X\}$. Restricting inputs to
$X$ gives
\[
 \rank H_{m,h}\le \min_{X\le E}\{h(r-\dim X)+m\dim\cL X\}.
\]
By Lemma~\ref{symbolic} the minimum is the noncommutative rank
of the block Hankel space with blocks in $\cL$. It equals
$\Psi_A(h,m)$ provided
\begin{equation}\tag{T}\label{tangent}
 \cL D_W\subseteq G_W
 \qquad\text{for every rational }W\le E\oplus F .
\end{equation}
Indeed, take $X=D_W$ for one inequality. Conversely, choose a
rational minimizer $X$ as in Section~\ref{ranksec} and take
$W=X\oplus\cL X$. A sufficient condition for \eqref{tangent} is
\begin{equation}\tag{G}\label{G}
   \dim E_A(W)=\max_{B\in\cL}\dim E_B(W)
         \qquad\text{for every rational }W\le E\oplus F .
\end{equation}
Indeed, under \eqref{G} the map $E_{A+tB}|_W$ has maximum
rank at $t=0$ for each $B\in\cL$. By the Flanders--Atkinson
lemma \cite[Lemma 2.2]{Pazzis}, its derivative sends the kernel
into the image.

For unequal lengths we count the outputs still observed at
each offset. Given finite sets $\cR_i$ of nonnegative integer
offsets, put $I(u)=\{i:u\in\cR_i\}$ and let $\pi_I$ retain the
coordinates in $I$. Intervals of offsets contain integers and
exclude the right endpoint. Set
\begin{equation}\label{capacity}
 f_{\cR}(X)=\sum_{u\ge0}\dim\pi_{I(u)}\cL X,\qquad
 f_h=f_{\cR(h)},\qquad \cR_i(h)=[0,(N_i-h)_+).
\end{equation}
For each integer $0\le h\le N$ let $X_h$ be the largest minimizer under
inclusion of
\begin{equation}\label{min}
                        f_h(X)-h\dim X,\qquad X\le E .
\end{equation}
These spaces are rational and satisfy $X_h\subseteq X_{h+1}$
and $X_N=E$ (Sections~\ref{ranksec} and~\ref{sectrec}). Define
\[
 \tau(v)=\min\{h:v\in X_h\},\qquad \tau_{\rm all}=\min\{h:X_h=E\}.
\]
\begin{theorem}[Directional prediction]\label{main}
Fix $A$ and $\cL$ satisfying \eqref{tangent}. In bases satisfying
\eqref{digits}, for $*\in\{\mathrm{lin},\mathrm{aff}\}$ we have
\begin{equation}\label{orders}
 L_b^*(v)=\tau(v)+o(N),\qquad L_b^*(\mathrm{all})=\tau_{\rm all}+o(N),
\end{equation}
as $N\to\infty$, uniformly in the admissible bases, the lengths
and the nonzero real directions $v$. In particular
\begin{equation}\label{all}
 \tau_{\rm all}=\min\{h:f_h(E)-f_h(X)\le h(r-\dim X)
                                  \text{ for all }X\le E\}.
\end{equation}
\end{theorem}

For equal lengths $f_h(X)=(N-h)\dim\cL X$, so the spaces $X_h$
sample a known flag \cite{HS,IOS}. Theorem~\ref{main} identifies
the jump at which $v$ enters this flag with the leading term of
its order. In fact, Proposition~\ref{prefixdefect} bounds the
error for arbitrary real blocks using only the rank defects at
the two adjacent widths $\tau(v)-1$ and $\tau(v)$.
Section~\ref{sectrec} also computes the jumps in \eqref{crossorders}.

\subsection{Related work and proof outline}
Earlier work on algebraic digits treats block complexity
\cite{ABcomplexity}, common blocks \cite{AB} and prescribed
congruences of prefixes \cite[Theorems 2.7 and 2.10]{Lin}.
In \eqref{rec} both the number and the values of the coefficients
can vary with $N$. L\^e and Vaaler \cite[Proposition 2]{LV}
give a Hankel rank criterion for multiplicative bad
approximability over Laurent series fields, where there are no
carries.

Theorem~\ref{rank} allows $A$ and the observed subspaces to
vary under a height bound. Decreasing input and output spaces
allow any base. For bases supported on a fixed finite set of
primes we also allow piecewise constant observations and digit
changes on short intervals. The key to applying the Subspace
Theorem is to find one rational $W$ for all intervals of a
short relation, even when inputs cancel (Lemma~\ref{negative}).
Section~\ref{sectrec} recovers the orders by translating row
and column relations.

In Section~\ref{profiletests} we minimize the rank of $YAX-T$
over rational injections $X$, surjections $Y$ and translations
$T$ of given sizes. These minima determine both $\Psi_A(h,m)$
and the largest multiplicative exponent under rational changes
of coordinates, by \eqref{psiprofile} and \eqref{omegaprofile}.
In Section~\ref{lowrank} we choose conjugate graphs simultaneously.
Sections~\ref{gapsection} and~\ref{framesec} combine this choice
with digit cancellation. Corollary~\ref{robust} preserves both
minimum exponents under all invertible rational changes of
coordinates and rational translations. This holds over any
prescribed $K$ with $d>k(2n-k)$, and over a suitable $K$ of each
degree $d\ge2n$. The digit estimates concern the original matrix.

All logarithms are natural unless otherwise indicated. Write
$x_+=\max(x,0)$, $[r]=\{1,\ldots,r\}$ and $E_J$, $F_I^*$ for the
coordinate subspaces of $E$, $F^*$ indexed by $J$, $I$, respectively.

\section{A rank theorem for algebraic digits}\label{ranksec}

Linear constraints on the digit blocks give an upper bound for
the rank. The graph of $A$ gives a lower bound without any such
constraints. We allow the input and output spaces to vary with
the offset, as required in Section~\ref{sectrec}.

\subsection{The upper bound from the matrix space}
An \emph{input schedule} $P=(P_a)$ and an \emph{output schedule}
$R=(R_u)$ assign subspaces $P_a\le E$ and $R_u\le F^*$ to
nonnegative integer offsets. Only finitely many are nonzero.
The associated Hankel map is
\begin{equation}\label{H}
 H_{R,P}(D):\bigoplus_a P_a\longrightarrow\bigoplus_u R_u^*,
 \qquad (x_a)\longmapsto
 \left(\ell\mapsto\sum_a\ell D_{u+a+1}x_a\right)_u .
\end{equation}
The same symbol denotes its matrix in any bases. For finite sets
$\cC_j,\cR_i$ of column and row offsets, take
$P_a=E_{\{j:a\in\cC_j\}}$ and $R_u=F_{I(u)}^*$. In coordinate
bases we recover $(d_{ij,u+a+1})_{(i,u),(j,a)}$.
For $X\le E$ and $Y\le F^*$ put
\begin{align*}
 c_P(X)&=\sum_a\dim(P_a\cap X), & c_R(Y)&=\sum_u\dim(R_u\cap Y),\\
 n_P&=c_P(E), & n_R&=c_R(F^*),\\
 f_R(X)&=n_R-c_R((\cL X)^\perp)
       =\sum_u\dim(R_u|_{\cL X}).
\end{align*}
Here $R_u|_{\cL X}$ denotes restriction to $\cL X$.
Constraining all inputs to the same $X$ gives the upper bound
\begin{align}
 \Phi&=\min_{X\le E}\{n_P-c_P(X)+f_R(X)\}\label{Phi}\\
     &= n_P+n_R-\max_{Y\cL X=0}\{c_P(X)+c_R(Y)\}.\label{dual}
\end{align}
In \eqref{dual}, $Y\cL X=0$ means that $Y$ annihilates $\cL X$.
For the full matrix space $\Phi=\min(n_P,n_R)$.

Let $\cH$ consist of the maps \eqref{H} as the blocks $D_n$
vary independently in $\cL$, one per antidiagonal. Recall that
$\nc\mathcal M=\min_U(\dim\operatorname{dom}\mathcal M-\dim U+
\dim\mathcal M U)$ for a matrix space $\mathcal M$ \cite{FR}.

\begin{lemma}\label{symbolic}
For finite offset sets, $\nc\cH=\Phi$. Under \eqref{digits}
we have $\rank H_{R,P}(D)\le\Phi$.
\end{lemma}
\begin{proof}
Taking $U=\bigoplus_a(P_a\cap X)$ gives $\dim U=c_P(X)$ and
$\dim\cH U\le f_R(X)$, hence $\nc\cH\le\Phi$.

Conversely, for $U\le\bigoplus_aP_a$ let $X_a$ be the projection
onto $P_a$ of the vectors in $U$ vanishing before $a$. Put
$X=\sum_a X_a$. Then $\dim U=\sum_a\dim X_a\le c_P(X)$.
Filter the output in reverse order. For such an input, setting
$D_{u+a+1}=B\in\cL$ and all other blocks to zero kills every
component after $u$. At $u$ we obtain $\ell\mapsto\ell Bx_a$.
As $a,x_a,B$ vary, these span a space of dimension
$\dim(R_u|_{\cL X})$ in the corresponding quotient. Summing gives
$\dim\cH U\ge f_R(X)$.
\end{proof}

\subsection{The arithmetic lower bound}
Replace $X,\cL X$ in \eqref{Phi} by $D_W,G_W$. With
$g_R(G)=\sum_u\dim(R_u|_G)$, put
\begin{equation}\label{Psi}
 \Psi_A(P,R)=\min_{W\le E\oplus F\ {\rm rational}}
 \{ n_P-c_P(D_W)+g_R(G_W)\}.
\end{equation}
The minimum exists by integrality. Taking $W=0$ or $E\oplus F$
gives $\Psi_A\le\min(n_P,n_R)$. Full input and output spaces
on prefixes give \eqref{rectintro}.

Fix a number field $K\subset\R$ and a $\Q$-basis of $K$.
Let $H_K(A)$ be the largest absolute numerator or positive
denominator among the reduced coordinates of the entries of $A$.
For a rational subspace $P$ let $H(P)$ be the least sup norm
bound for an integral basis over $\R$, with $H(0)=1$.
Fix $\eta(M)\ge1$ with $\eta(M)=o(M)$ and assume
\begin{equation}\label{movingbound}
       \max\big\{H_K(A),\max_a H(P_a),\max_u H(R_u)\big\}
           \le b^{\eta(M)} .
\end{equation}

\begin{theorem}[Rank of algebraic digits]\label{rank}
Let $A\in(K\cap[0,1))^{s\times r}$. Let $P,R$ be rational
schedules supported in $[0,M)$, each constant on the intervals
of a partition into at most $J_0$ pieces. Under \eqref{movingbound},
\begin{equation}\label{rankformula}
        \rank H_{R,P}(D')\ \ge\ \Psi_A(P,R)-o(M)
\end{equation}
uniformly in the following two cases, with $K$, its basis,
$r,s,J_0$ and $\eta$ fixed.
\begin{enumerate}
\item Both schedules decrease by inclusion, $b\ge2$ is arbitrary
and $D'=D$.
\item The schedules are arbitrary and all prime divisors of $b$
belong to a fixed finite set $\cP$. In each entry one may replace
the digits arbitrarily within at most $J_0$ intervals of total
length at most $\eta(M)$, using digits in base $b$.
\end{enumerate}
If $A\in\cL$ satisfies \eqref{tangent}, then $\Psi_A=\Phi$.
In particular, if also $D'_n\in\cL$ on the offsets used, then
\begin{equation}\label{exactrank}
          0\le \nc\cH-\rank H_{R,P}(D')=o(M).
\end{equation}
\end{theorem}

For fixed data, adding a constant to $\eta$ ensures \eqref{movingbound}.
Part~1 allows different prefix lengths for every row and column.
In part~2, if the changes violate \eqref{digits}, the lower bound
$\Phi-o(M)$ still holds under \eqref{tangent} for $A\in\cL$,
but the upper bound $\Phi$ may fail.

\subsection{Duality and equality of the two bounds}
Transposition interchanges the schedules and preserves $\Psi_A$.
Indeed, $W'=\{(-v,u):(u,v)\in W^\perp\}$ gives the pair
$G_W^\perp,D_W^\perp$ for $A^{\mathsf T}$, and both objectives
equal $n_P+n_R-c_P(D_W)-c_R(G_W^\perp)$.

Both $-c_P$ and $f_R$ are submodular, the latter because
$\cL(X+Y)=\cL X+\cL Y$ and $\cL(X\cap Y)\subseteq\cL X\cap\cL Y$.
The minimizers in \eqref{Phi} are therefore closed under sums
and intersections. For rational data the largest complex minimizer
is fixed by $\operatorname{Aut}(\CC/\Q)$, so its echelon basis is
rational and it also gives the real optimum.

For fixed finite lists of input and output spaces, the dimensions
in \eqref{Phi} have only finitely many possible profiles. Sum the
spaces realizing each profile. The largest minimizer is the sum
of these fixed spaces over the minimizing profiles. Thus only
finitely many largest minimizers occur as multiplicities vary,
in both \eqref{Phi} and \eqref{min}.

If $A\in\cL$ and $X$ is a rational minimizer, then
$W=X\oplus\cL X$ gives $D_W=X$, $G_W=\cL X$. Thus $\Psi_A\le\Phi$.
Under \eqref{tangent}, $g_R(G_W)\ge f_R(D_W)$ for every rational
$W$, proving the reverse inequality. Lemma~\ref{symbolic} now
supplies the upper bound in \eqref{exactrank}.

\subsection{Reduction to independence}
To prove \eqref{rankformula} we delete $\Delta=n_P-\Psi_A$ columns
to enforce all rational subspace inequalities at once. Shortening
the remaining intervals will make the relevant inequalities strict.

\begin{lemma}\label{delete}
There are subspaces $\widetilde P_a\le P_a$ with
$n_{\widetilde P}=\Psi_A$ such that
\begin{equation}\label{weak}
         c_{\widetilde P}(D_W)\le g_R(G_W)\qquad
                  (W\le E\oplus F\ {\rm rational}).
\end{equation}
The new schedule has at most $(r+1)J_0$ constant pieces and is
decreasing when $P$ is decreasing. The retained basis vectors
may be chosen from the union of the given integral bases.
\end{lemma}
\begin{proof}
The function $F_P(W)=c_P(D_W)-g_R(G_W)$ is supermodular.
The first term sums dimensions of intersections with fixed
graph subspaces. The second sums ranks of fixed maps on $W$. Thus rational maximizers are closed under intersection.
Let $W_0$ be the smallest.

On each constant piece use an integral basis and assign each
vector a prefix of the piece. For decreasing schedules use one
adapted basis on the whole range. Extend from the smallest
space upwards, choosing new vectors from the given bases to
preserve the height bound.

If $\max F_P>0$, choose a piece on which $D_{W_0}\cap P_a\ne0$
and take the last such $a$ there. For decreasing schedules take
the last such $a$ globally. Some basis direction used by a
nonzero vector of the intersection ends at $a$, for otherwise
that vector would survive at the next offset. Delete this direction
at $a$ alone. This preserves the prefixes and lowers $F_P(W)$ by
one for every maximizer, since $D_W\supseteq D_{W_0}$. All other
values are integral, smaller and nonincreasing.

The maximum starts at $\Delta$ and drops by one at each step.
At termination each original piece has at most $r$ changes.
\end{proof}

\smallskip\noindent\emph{A strict inequality.}
Write $P$ for the retained schedule and assume $n_P>0$.
Fix $0<\delta<1$ and put $m=\lceil\delta M\rceil$.
In case~1 truncate every input prefix by $m$ on the right,
so $\widehat P_a=P_{a+m}$. In case~2 truncate each nonzero
constant piece by $m$, discarding pieces of length at most $m$.
The surviving pieces are separated by at least $m$.
Use the analogous bases for the rows without truncation.

Either construction costs $O(m)$ columns. By \eqref{weak},
\begin{equation}\label{margin}
 g_R(G_W)-c_{\widehat P}(D_W)\ge m\quad
       \text{if }D_W\cap\widehat P_a\ne0\text{ for some }a .
\end{equation}
Indeed, in case~1 the loss in $c_P(D_W)$ comes from the first
$m$ offsets. In case~2 it suffices to count the deleted end of
one piece still meeting $D_W$. Discard scalar row intervals
shorter than $\kappa m$. Their number is bounded, so for small
fixed $\kappa>0$ this costs at most $m/4$ rows. Write $R$ for
the restriction. The margin is now at least $3m/4$.

It remains to prove independence of the retained columns for
fixed $\delta$ and all large $M$, then let $\delta\to0$.

\subsection{Short integral relations}\label{filtersec}
We translate a dependence to apply Siegel's lemma, then remove
the common factor responsible for vanishing at $b$.

Write $v_l$ for the integral input vectors on $[u_l,v_l')$ and
$\ell_e$ for the integral output covectors on $[a_e,t_e)$.
Their entries are at most $B^{o(1)}$ in absolute value, where
$B=b^M$, by \eqref{movingbound}. Let $P(t),R(t)$ be the spans
of the vectors and covectors active at real $t$ on these
half-open intervals. The active families are independent.
In case~1 all input vectors are independent.

Leave digits beyond $2M$ unchanged. Put $A'=\sum_{n\ge1}D'_nb^{-n}$
and $d'_{el,n}=\ell_e D'_n v_l$. These scalars are integers of
absolute value at most $Cb$, with $1\le C=B^{o(1)}$. Let $S$
denote the forward shift and $\|Q\|_1$ the sum of the absolute
values of the coefficients of a polynomial tuple. Set
\[
 w=\left\lceil\sqrt{M(1+\log_b(2MC))}\right\rceil=o(M).
\]
\begin{lemma}\label{filter}
A column dependence gives integral polynomials $Q_l$ with
$(Q_l(b))_l\ne0$, $\log_b\|Q\|_1=O(w)$ and
$\supp Q_l\subseteq[u_l,v_l'+O(w))$. For each $e$ there is
an integer $p_e$ such that
\begin{equation}\label{ap}
 \left|\ell_e A'\sum_l v_l Q_l(b)-b^{-a_e}p_e\right|
                            \le b^{-t_e+O(w)} .
\end{equation}
\end{lemma}
\begin{proof}
Following \cite[Lemma 6.3]{JointSeven}, represent a nonzero relation
by real polynomials $P_l$ supported on the input intervals.
Extend these intervals by $w$ on the right and drop the last $w$
offsets of each row interval. The translates $X^jP$, $0\le j\le w$,
give independent relations. The new matrix has $n=O(M+w)$ columns
and rank at most $n-w$. Siegel's lemma \cite[Theorem 4.22]{Evertse}
applied to a row basis gives a nonzero integral relation $F$
(take a unit vector in rank zero) with
$D_0=\log_b\|F\|_1\ll\log_b(2n)+(n/w)\log_b(2n(C+1)b)=O(w)$.

Write $F_l=(X-b)^j Q_l$ with $j$ maximal. The lowest nonzero
coefficient of any nonzero $F_l$ gives $j\le D_0$. Writing
$(X-b)^{-j}=\sum_{a\ge0}\lambda_a X^a$, we have
\[
 \sum_a|\lambda_a|=(b-1)^{-j}\le1,\qquad
 \sum_{a\ge T_0}|\lambda_a|\le b^{-T_0/2}(b-\sqrt b)^{-j}
                              \le b^{-T_0/2+2j}.
\]
Thus $\|Q\|_1\le\|F\|_1$. With
$T_0=\lceil8D_0+4\log_b(2Cb)\rceil=O(w)$, the tail contributes less than
one both to each coefficient of $Q$ and to each entry of
\[
 \sum_l Q_l(S)d'_{el}
       =\sum_{a\ge0}\lambda_a S^a\sum_l F_l(S)d'_{el}.
\]
Absolute convergence justifies the identity on bounded sequences.
By integrality, wherever the truncation at $a<T_0$ vanishes so
does the full sum. This proves the support bound and gives
vanishing at $u+1$ for $a_e\le u<t_e-w-T_0$. Finally, with
$z_{el,n}=\sum_{k=1}^n d'_{el,k}b^{n-k}$, shifting gives
\[
 \ell_e A'\sum_l v_l Q_l(b)-b^{-a_e}\sum_l(Q_l(S)z_{el})_{a_e}
   =\sum_{u\ge a_e} b^{-u-1}\sum_l(Q_l(S)d'_{el})_{u+1}.
\]
The right side is $O(Cb\|Q\|_1 b^{-t_e+w+T_0})$, proving \eqref{ap}.
\end{proof}

\smallskip\noindent\emph{The interval coordinates.}
Suppose dependence persists along a sequence $M\to\infty$ for
fixed $\delta$. Pass to a subsequence with fixed numbers of
input and output intervals and of disjoint intervals covering
the changes in each entry. A change on $d$ digits ending at $k$
contributes $ab^{-k}$ to $A'-A$, with $|a|\le b^d=B^{o(1)}$.
Omit zero terms and pass to limits of all $k/M$.
Write $A'=A+T_0'+T$, collecting in $T_0'$ the terms with
$k/M\to0$. Then $b^zT_0'$ is integral for some $z=o(M)$,
and the entries of $T$ are sums of terms
\begin{equation}\label{small}
 t_\nu=a_\nu b^{-k_\nu},\quad 0<|a_\nu|=B^{o(1)},\quad
 a_\nu\in\Z,\qquad k_\nu/M\longrightarrow\omega_\nu>0 .
\end{equation}
In case 1 take $T=T_0'=0$ and $z=0$. Set
$C_l=b^z Q_l(b)$, $q=\sum_l v_l C_l$ and
$Z_e=b^{z-a_e}p_e-\ell_e T_0'q$. As $q\in b^z\Z^r$, we have
\begin{align}
 0\ne(C_l)_l,\quad C_l&\in b^{u_l}\Z,\quad
 |C_l|\le b^{v_l'+O(w)+z},\qquad q=\sum_l v_l C_l,\label{Cdata}\\
 Z_e&\in b^{-a_e}\Z,\qquad
 |\ell_e(A+T)q-Z_e|\le b^{-t_e+O(w)+z}.\label{Zdata}
\end{align}
From now on $C=(C_l)_l$. Lemma~\ref{filter} ensures $C\ne0$,
but different intervals may cancel in $q$. We therefore keep
the full tuple $(C,Z)$.

\subsection{One rational subspace for all intervals}\label{weights}
Omit $T$ for now and put $E_e=\ell_e A q-Z_e$.
By \eqref{Cdata} and \eqref{Zdata}, the real weights in base-$b$
digits are $v_l'$ for $C_l$ and $-t_e$ for $E_e$. The finite
places together contribute $-u_l$ for $C_l$ and $a_e$ for $Z_e$.
Both weights vanish in case~1. In case~2 use
$\prod_{p\in\cP}|b|_p=b^{-1}$.
\begin{lemma}\label{negative}
For every nonzero rational subspace $U$ of the $(C,Z)$-space,
there are two bases of $U^*$, one from each list, of combined
weight at most $-cm$, with $c>0$ independent of $U,M,\delta$.
\end{lemma}
\begin{proof}
Let $d=\dim U$ and write $\rho$ for rank on $U$. Choose both
bases greedily in order of increasing weight \cite{Edmonds}.
Their combined weight is $\int_{\R}g(t)\,dt$, where
\[
 g(t)=d-\rho(\text{real forms of weight }\le t)
         -\rho(\text{finite forms of weight }\le -t).
\]
Indeed, each basis realizes the rank of every initial segment,
and $1-\ind_{a\le t}-\ind_{b\le-t}$ integrates to $a+b$.
We may ignore the finitely many endpoints.

For all $t$ we use the same rational subspace
\[
 W=\{(x,p):\text{some }(C,Z)\in U\text{ satisfies }
          x=\textstyle\sum_l v_l C_l,\quad Z_e=\ell_e p\text{ for all }e\}.
\]
Put $D=D_W$ and $G=G_W$ as in \eqref{Psi}. For $t>0$, the
real list at $-t$ consists of the $E_e$ with $t_e>t$. The
finite list contains all $C_l$ and the $Z_e$ with $a_e\le t$.
Together they span $U^*$. Each active $E_e$ lies in both spans.
On tuples representing $(x,p)\in W$ it equals $\ell_e(Ax-p)$. Thus
\begin{equation}\label{gain}
 g(-t)\le-\rho(E_e:a_e\le t<t_e)\le-\dim(R(t)|_G).
\end{equation}
At $t>0$ the real list contains all $E_e$ and the $C_l$ with
$v_l'\le t$. The finite list consists of the $C_l$ with $u_l\ge t$.
On the common kernel, $Z_e=\ell_e A q$ and only active inputs
contribute to $q\in D$. Their independence makes $q$ injective
on this kernel, so
\begin{equation}\label{loss}
                     g(t)\le\dim(D\cap P(t)).
\end{equation}
If $D$ meets any retained input space nontrivially, integrating
\eqref{gain} and \eqref{loss} gives at most
$c_{\widehat P}(D)-g_R(G)\le-3m/4$ by the margin after row deletion.

Otherwise $g(t)\le0$ for $t>0$. If some $E_e$ is nonzero on $U$,
\eqref{gain} gives $g(-t)\le-1$ throughout its interval of length
at least $\kappa m$. If all $E_e$ vanish, then $q\in D$ on $U$.
In case~1 this forces $q\in D\cap P(0)=0$, hence $C=0$ by
independence and then $Z=0$, contradicting $U\ne0$.

In case~2 take the first input piece whose coordinates do not
all vanish on $U$. Its space meets $D$ trivially, so its
contribution to $q$ is nonzero in $E/D$ and cancels the sum
of the later contributions. Throughout the gap before the next
piece, a nonzero scalar component lies in both spans and the
common kernel is zero. Thus $g(t)\le-1$ on an interval of length
at least~$m$.
\end{proof}

\subsection{Forms with coefficients of small height}\label{liftsec}
We use the Subspace Theorem \cite{Schlick,Schmidt} in the
normalization of \cite[Theorem 1.1]{EvertP}, with
$\cP=\varnothing$ in case~1. For independent real algebraic forms
$L_1,\ldots,L_d$ in $d\ge2$ variables and $\eps>0$, the nonzero
integral solutions of
\begin{equation}\label{st}
 \prod_{i=1}^d |L_i(x)|\prod_{p\in\cP}\prod_{i=1}^d|x_i|_p
                  \le\norm{x}_\infty^{-\eps}
\end{equation}
lie in finitely many proper rational subspaces. In dimension one
the product is bounded away from zero. The primitive version
suffices since $g\prod_{p\in\cP}|g|_p\ge1$ for positive integers
$g$. In case~2 scaling by a power of $b$ preserves the product.

To fix the coefficients in \eqref{st}, we use the monomial
argument of Ru and Vojta \cite{RV}. Consider the rational
coordinate sequences of $A$ in the fixed basis of $K$, the
entries of $v_l,\ell_e$, the $t_\nu$ and the coordinates $(C,Z)$.
By a countable diagonal selection, every rational polynomial in
these sequences is either eventually zero or eventually nonzero.
Modulo eventual equality their rational functions thus form a field.

Let $\mathbb L$ be the subfield generated over $\Q$ by the
coordinates of $A$ and the entries of $v_l,\ell_e$ alone.
By \eqref{movingbound} its elements have numerators and denominators
of size $B^{o(1)}$. Expanding relations in the fixed basis of $K$
shows that adjoining $K$ preserves the ranks of rational-valued
lists. In particular every fixed matrix over $\mathbb L K$ retains
its rank at all sufficiently late specializations.

\begin{lemma}\label{slow}
Let $x_1,\ldots,x_n$ be rational-valued sequences in the selected
field, independent over $\mathbb L$, with $|x_i|\le B^{O(1)}$.
Assume they are
integral in case~1 and have denominators dividing a common power
$b^{O(M)}$ in case~2. For independent forms $L_1,\ldots,L_n$ over
$\mathbb L K$ and fixed $\gamma>0$, the inequality
\[
   \prod_i|L_i(x)|\prod_{p\in\cP}\prod_i|x_i|_p\le B^{-\gamma}
\]
cannot hold infinitely often.
\end{lemma}
\begin{proof}
Pass to a subsequence on which the inequality holds. The diagonal
selection preserves independence. Expand the coefficients in
the basis of $K$ and collect their coordinates in a list $u$
over $\mathbb L$. Choose nested monomial bases $\mathcal M_j$
over $\Q$ for the spans of the monomials in $u$ of degree at
most $j$. Since $N_j=|\mathcal M_j|$ grows at most polynomially,
for any $\eps>0$ some $j$ satisfies $N_{j+1}\le(1+\eps)N_j$.

The coordinates $m'x_i$, $m'\in\mathcal M_{j+1}$, are independent
over $\Q$. In these coordinates the $nN_j$ forms $mL_i(x)$,
$m\in\mathcal M_j$, have fixed algebraic coefficients. They are
independent over $K$ by invertibility of the coefficient matrix
of the $L_i$ and independence of $\mathcal M_j$ over $K$.
Complete them by coordinate forms and use all coordinates at
the finite places. The product in \eqref{st} is at most
\[
 B^{-\gamma N_j+O(n(N_{j+1}-N_j))+o(1)}.
\]
Each $m\in\mathcal M_j$ contributes a factor $B^{o(1)}$ from
the multipliers. Each extra coordinate costs $B^{O(1)}$, with
a constant independent of $j$. Choose $\eps$ small enough to
make the exponent strictly negative. In case~2 first clear the
power of $b$ at no cost. The remaining denominators require only
a factor $B^{o(1)}$. The resulting integral vectors have norm
$B^{O(1)}$, so \eqref{st} gives a fixed rational relation on an
infinite subsequence, contradicting independence. In dimension
one the product bound already gives a contradiction.
\end{proof}

\subsection{Proof of Theorem~\ref{rank}}
Suppose first that $T=0$. A basis of all $\mathbb L$-linear
relations among $(C,Z)$ cuts out a nonzero rational space $U$
at each sufficiently late specialization. Choose the two bases
of Lemma~\ref{negative}, fixing their indices on a subsequence.
The finite coordinates are independent over $\mathbb L$, and
the real forms in these coordinates have invertible matrix over
$\mathbb L K$. By \eqref{Cdata}--\eqref{Zdata} the product in
Lemma~\ref{slow} is at most $B^{-c\delta+o(1)}$, a contradiction.
Here $Z_e$ contributes at most $b^{a_e}$ at the finite places
in case~2.

\smallskip\noindent\emph{Changes away from the initial digits.}
For $T\ne0$ the heights of the $t_\nu$ in \eqref{small} grow
as positive powers of $B$. To keep them out of the coefficients
in Lemma~\ref{slow}, we order their monomials by decay rate,
as in \cite[Section 2.4]{JointSeven}.

Let $n$ be the number of coordinates in $(C,Z)$ and $a$ the
number in $C$.
Fix an eventually nonzero $C_{l_0}$. In the rest of this proof
$m$ denotes a monomial $\prod_\nu t_\nu^{h_\nu}$ of weight
$\lambda(m)=\sum_\nu h_\nu\omega_\nu$. Every $\mathbb L$-linear
relation among monomials splits by weight. Indeed, multiplying
the terms of weight $\lambda$ by $b^{\lfloor\lambda M\rfloor}$
gives numerators and denominators of size at most $B^{o(1)}$.
A nonzero sum of these terms has modulus at least $B^{-o(1)}$.
The terms of least weight must therefore cancel. Iterate.

Choose nested monomial bases $\cB_k$ over $\mathbb L$, respecting
weights, for the spans in degree at most $k$. By polynomial growth
of $d_k=|\cB_k|$, for each $\eps>0$ some fixed $k$ satisfies
\[
                 d_{k+1}-d_k\le\eps d_k .
\]

Process $\cB_{k+1}$ in decreasing weight, breaking ties arbitrarily.
For $m\in\cB_k$ take the list $m(C,Z)$, and for the remaining
\emph{outer} monomials take only $mC$. At each step work modulo
the $\mathbb L$-span of earlier lists. If the current list has
rank $d'$ in this quotient, its relations cut out a subspace of
dimension $d'$ in the original coordinate space. This means
imposing all linear equations whose left sides lie in the earlier
span. Late specializations are rational of the same dimension.

At each inner step with $d'>0$ apply Lemma~\ref{negative}, fixing
both index sets on a subsequence. Retain the coordinates of the
finite basis. Lift the real forms to $mC_l$ or
\begin{equation}\label{lift}
                    m\big(\ell_e(A+T)q-Z_e\big).
\end{equation}
For $m\in\cB_k$, each $mt_\nu$ is a combination over $\mathbb L$
of earlier monomials, since its weight is strictly greater.
Thus $m\ell_e Tq$ lies in the span of earlier coordinates.
This explains why we keep $mC$ even at outer steps. The resulting
change of basis over $\mathbb L K$ is block triangular, with
invertible diagonal blocks by construction.

By \eqref{Cdata}--\eqref{Zdata}, multiplication by $m$ subtracts
$\lambda(m)$ from each real exponent to base $B$. By \eqref{small}
it adds at most $\lambda(m)+o(1)$ to the combined finite
exponent of each coordinate.
The counts agree, so the combined exponent at this step is at
most $-c\delta+o(1)$. At an outer step take the same basis
from $mC$ at all places. Its exponent is at most $a+o(1)$
since $0\le(v_l'-u_l)/M\le1$.

Put $D'=d_{k+1}-d_k$. The products $mC_{l_0}$ are independent,
so the total rank is at least $d_{k+1}$. Outer steps contribute
at most $aD'$ to this rank. At least $(d_k-aD')/n$ inner steps
therefore have positive rank. The total exponent is at most
\[
             -\frac{c\delta}{n}(d_k-aD')+aD'+o(1).
\]
Choose $\eps$ with $a\eps(1+c\delta/n)<c\delta/(2n)$.
The exponent is then at most $-c\delta d_k/(2n)+o(1)$.
The retained coordinates are independent over $\mathbb L$, of
size $B^{O_k(1)}$, with denominators dividing a common power
$b^{O_k(M)}$. This contradicts Lemma~\ref{slow}.

The shortened columns are thus independent for all large $M$.
By Lemma~\ref{delete},
$\rank H_{R,P}(D')\ge\Psi_A(P,R)-O(\delta M+1)$ with a constant
independent of $\delta$. Let $\delta\to0$.\qed

\subsection{A formula using the conjugates}
Let $A_1,\ldots,A_d$ be the images of $A$ under the embeddings
of $K$, counted with multiplicity. Complexify the rational spaces
and put
\[
  \cL_\Delta=\Span_{\CC}\{ e_{ji}\otimes(A_j-A_i):1\le i,j\le d\},
\]
where $e_{ji}$ is a matrix unit. Let $\cH_\Delta$ be the space
in \eqref{H} for $\cL_\Delta$ and the schedules
$P_a^{\oplus d},R_u^{\oplus d}$.

\begin{proposition}\label{conj}
For arbitrary finite rational schedules,
$\nc\cH_\Delta=d\,\Psi_A(P,R)$.
\end{proposition}
\begin{proof}
Write $D_i(W),G_i(W)$ for the spaces associated with $A_i$.
Over complex subspaces $W$ minimize
\[
 \sum_i\{n_P-c_P(D_i(W))+g_R(G_i(W))\}.
\]
By submodularity as in Lemma~\ref{delete}, the largest minimizer
is unique. Automorphisms over $\Q$ permute the summands, so this
minimizer is rational. The summands agree there, giving the
minimum $d\,\Psi_A$.

Given $W$ take $X_i=D_i(W)$. Then
$G_j(W)\supseteq\sum_i(A_j-A_i)X_i$. Conversely given $X_i$ take
$W=\sum_i\{(x,A_ix):x\in X_i\}$. This gives $D_i(W)\supseteq X_i$
and equality for every $G_j(W)$. Consequently the minimum equals
\[
 \min_{(X_i)}
 \left\{\sum_i(n_P-c_P(X_i))+
           \sum_j g_R\left(\sum_i(A_j-A_i)X_i\right)\right\}.
\]
This is \eqref{Phi} for $\cL_\Delta$, since replacing a subspace
by the direct sum of its projections enlarges the input
intersections without changing its image under $\cL_\Delta$.
Apply Lemma~\ref{symbolic} over $\CC$.
\end{proof}

\subsection{Rational compressions and criteria for full rank}\label{profiletests}
For an $s\times r$ real matrix $A$ and integers $0\le p\le r$,
$0\le q\le s$, put
\[
 \rho_A(p,q)=\min_{X,Y,T}\rank(YAX-T).
\]
Here $X\in\Q^{r\times p}$ and $Y\in\Q^{q\times s}$ have full
rank and $T\in\Q^{q\times p}$. We set $\rho_A(p,q)=0$ if $pq=0$.
Composition shows that invertible rational changes of input and
output coordinates and rational translations preserve $\rho_A$.
Also $\rho_{A^{\mathsf T}}(q,p)=\rho_A(p,q)$.

\begin{proposition}[Rational compressions]\label{compressionprofile}
For full prefixes,
\begin{equation}\label{psiprofile}
 \Psi_A(h,m)=\min_{p,q}
 \{h(r-p)+m(s-q)+(h+m)\rho_A(p,q)\}.
\end{equation}
Let $P\le E$ and $R\le F^*$ be rational spaces of dimensions
$j$ and $i$, respectively. For each rational $W\le E\oplus F$
there are $0\le p\le j$, $0\le q\le i$ such that
\begin{equation}\label{profiletest}
 \dim(D_W\cap P)\le p-\rho_A(p,q),\qquad
 \dim(R|_{G_W})\ge i-q+\rho_A(p,q).
\end{equation}
\end{proposition}
\begin{proof}
Every rational subspace $W$ has the form
\begin{equation}\label{graphpresentation}
 W=\{(Xu,y):u\in\R^p,\ Yy=Tu\}.
\end{equation}
Indeed, take the columns of $X$ to be a rational basis of the
input projection of $W$ and choose $Y$ with
$\ker Y=\{y:(0,y)\in W\}$. Lifting the columns of $X$ to
rational vectors of $W$ and applying $Y$ to their outputs gives
$T$. Conversely, each such triple defines a rational subspace.
For $\rho=\rank(YAX-T)$ we have
\begin{equation}\label{graphdimensions}
        \dim D_W=p-\rho,\qquad \dim G_W=s-q+\rho .
\end{equation}
Substitution in \eqref{rectintro} gives \eqref{psiprofile}.

Now restrict the inputs of $W$ to $P$ and project the outputs
onto $R^*$. In rational bases this gives a test space for an
$i\times j$ compression of $A$. Its graph intersection contains
the image of $D_W\cap P$, and its error space lies in the image
of $G_W$ in $R^*$. Apply \eqref{graphdimensions} in these
dimensions. The resulting test of sizes $p,q$ is also a test
on $A$ by composition, so $\rho\ge\rho_A(p,q)$.
\end{proof}

\smallskip\noindent\emph{Full rank.}
For an $i$ by $j$ matrix $C$ consider the condition
\begin{equation}\label{ss}
 i\dim(W\cap\operatorname{graph}C)\le j\dim E_C(W)
          \quad\text{for all rational }W\le\R^j\oplus\R^i.
\end{equation}
For coordinate observations we require \eqref{ss} on every
nonempty submatrix of $A$. Denote this condition by \textup{(S)}.
For algebraic matrices it is the strong extremality criterion of
Breuillard and de Saxc\'e \cite[Section 3.4]{BS}.

For rational observations the corresponding condition is
\begin{equation}\tag{Q}\label{Q}
       \rho_A(p,q)\ge\frac{pq}{p+q}
           \qquad(1\le p\le r,\ 1\le q\le s).
\end{equation}
This condition is invariant under transposition.

For each rational $W$ put $D=D_W$, $G=G_W$. Both tests reduce to
the following inequality for pairs of observation spaces,
\begin{equation}\label{ratio}
 \frac{\dim(D\cap P)}{\dim P}\le
 \frac{\dim(R|_G)}{\dim R}\qquad(P\le E,\ R\le F^*,\ P,R\ne0).
\end{equation}
If \eqref{ratio} holds for every nonzero pair drawn from the
schedules and every rational $W$, then $\Psi_A=\min(n_P,n_R)$.
Indeed, let $\theta$ be the largest left side for fixed $W$,
or zero for an empty input list. The
objective in \eqref{Psi} is at least $(1-\theta)n_P+\theta n_R$.
Thus \eqref{rankformula} gives full rank up to $o(M)$.

For $P=E_J$ and $R=F_I^*$, \eqref{ratio} for every rational $W$
is equivalent to \eqref{ss} on the corresponding submatrix.
One direction follows by restriction and projection as above.
For the converse, lift a test space for the submatrix by
allowing all outputs outside $I$.

For rational $P,R$ of dimensions $j,i$, respectively,
\eqref{Q} gives $(p+q)\rho\ge pq$ for $\rho=\rho_A(p,q)$,
also when $pq=0$. Thus
\[
 i(p-\rho)\le p(i-q+\rho)\le j(i-q+\rho),
\]
which proves \eqref{ratio} by \eqref{profiletest}. Conversely,
apply \eqref{ratio} to \eqref{graphpresentation} with
$P=\im X$ and $R$ the row space of $Y$. The two dimensions in
\eqref{ratio} are $p-\rank(YAX-T)$ and $\rank(YAX-T)$, giving
\eqref{Q}.

For example let $t=2^{-1/3}$ and
\[
 A=(1,t)^{\mathsf T}(t,1-t^2)
   =\begin{pmatrix}t&1-t^2\\ t^2&t-1/2\end{pmatrix}.
\]
For nonzero rational $x,y$, the coefficients of $t,t^2$ in
$y^{\mathsf T}Ax$ are $y_1x_1+y_2x_2$ and $y_2x_1-y_1x_2$.
They cannot both vanish. Every nonempty rational compression
therefore has an irrational entry, enough for \eqref{Q} in size
two. This rank-one example has the least possible degree, three
(Section~\ref{lowrank}). The observations act directly on the
digits, so no change of basis need commute with digit extraction.

To separate the tests, let
$A=\left(\begin{smallmatrix}a&b'\\b'&a\end{smallmatrix}\right)$,
where $a,b'\in(0,1)$ are algebraic and $1,a,b'$ are rationally
independent. Every proper submatrix passes \eqref{ss} by row or
column independence. Failure for $A$ would give a rational line
in its graph or a rational hyperplane containing it, both impossible.
Thus \textup{(S)} holds, yet $(1,-1)A(1,1)^{\mathsf T}=0$ and
the same identity holds for every $D_\nu$. In particular
$\rho_A(1,1)=0$. By \eqref{omegaprofile} below, this matrix has
$\omega^\times(A)=1$ and $\Omega_{\rm rat}(A)=\infty$.

\section{Directional recurrence orders}\label{sectrec}

A short recurrence produces many translates of a column
combination with the same image. Failure of linear prediction
gives a row functional annihilating the preceding columns.
For full prefixes these two observations bound the order in
terms of two adjacent rank defects.

\subsection{Restricted starting positions}
Let $\cT_i\subseteq[0,N_i)$ be a union of at most $J$ intervals.
At order $h$ require \eqref{rec} only for
\begin{equation}\label{starts}
                  u\in\cR_i(h)=\cT_i\cap[0,(N_i-h)_+).
\end{equation}
Use these sets in \eqref{min} and in the thresholds. Only the
starting positions change. Each prediction uses $h$ consecutive blocks.

\begin{corollary}\label{interrec}
Fix $A,\cL$ as in Theorem~\ref{main} and use \eqref{starts}.
In case~2 of Theorem~\ref{rank}, with the same bounds on edits
and $D'_n\in\cL$, the edited sequence satisfies \eqref{orders}
and \eqref{all}, uniformly in the endpoints for fixed
$J,J_0,\cP,\eta$. Under \textup{(S)} the conclusions hold for
the full matrix space without further restrictions on the edits.
\end{corollary}

\subsection{Finite bounds for prefixes}
We first check that the thresholds are well defined for both
\eqref{capacity} and \eqref{starts}. Deleting a scalar row
induces a surjection of image quotients. Thus for $U\le V$ the
difference $f_R(V)-f_R(U)$ drops by at most one and cannot increase.
For $h<h'$ put $j=\dim X_h-\dim(X_h\cap X_{h'})$.
Optimality and submodularity give
\[
 h'j\le f_{h'}(X_h+X_{h'})-f_{h'}(X_{h'})
 \le f_h(X_h)-f_h(X_h\cap X_{h'})\le hj.
\]
Thus $j=0$, so $X_h\subseteq X_{h'}$. Since $X_N=E$, all thresholds exist.

For the next result let $D_\nu$ be arbitrary real blocks in a
fixed real matrix space $\cL$. Write $L^{\rm lin},L^{\rm aff}$
for the orders in \eqref{rec}. At width $t$ take all inputs at
offsets $0,\ldots,t-1$ and all starts in
$\cR_i(t)=[0,(N_i-t)_+)$. Denote the map \eqref{H} by $H_t$,
with $\rank H_0=0$. For $0\le t\le N$ put
\[
 \Phi_t=t(r-\dim X_t)+f_t(X_t),\qquad
 \delta_t=\Phi_t-\rank H_t\ge0,\qquad \delta_{-1}=0 .
\]

\begin{proposition}[Finite prediction bounds]\label{prefixdefect}
For $0\ne v\in E$ and $a=\tau(v)$,
\begin{equation}\label{twodefects}
 \begin{aligned}
 a-1-\delta_{a-1}&\le L^{\rm lin}(v)\le a+\delta_a,\\
 a-2-\delta_{a-1}&\le L^{\rm aff}(v)\le a+\delta_a .
 \end{aligned}
\end{equation}
The same bounds hold for the common orders with $a=\tau_{\rm all}$.
\end{proposition}
\begin{proof}
For the lower bounds suppose $a>0$ and put $t=a-1$. We need
only consider a recurrence of order $h<t$. Its $t-h$ translates
in $E^{\oplus t}$ are independent modulo $X_t^{\oplus t}$,
since their leading coefficients $v+X_t$ are nonzero and occur
at distinct degrees. Their images under $H_t$ vanish in the
linear case. In the affine case all have the same image, constant
on each row interval. Since $H_t(X_t^{\oplus t})$ has dimension
at most $f_t(X_t)$, we obtain $\delta_t\ge t-h$ and
$\delta_t\ge t-h-1$, respectively.

For the upper bound let $X=X_a$, $d=\delta_a$ and $h=a+d$.
We may assume $h<N$. For $I_j(u)=\{i:u\in\cR_i(j)\}$ set
\[
             \cV_j(X)=\bigoplus_{u\ge0}\pi_{I_j(u)}\cL X .
\]
The image $H_a(X^{\oplus a})$ has codimension at most $d$ in
$\cV_a(X)$, since the remaining columns contribute at most
$a(r-\dim X)$ to the rank.

Suppose $H_h(X^{\oplus h})$ is a proper subspace of $\cV_h(X)$.
Take a nonzero functional on $\cV_h(X)$ annihilating this image.
Represent its components by row vectors $\lambda_u$ on the
observed coordinates and extend by zero to $F$. Its translates
by $0,\ldots,d$ are supported on the rows at width $a$.
They annihilate $H_a(X^{\oplus a})$ by the Hankel identity,
since a shift by $l\le d$ sends a column index $j<a$ to
$j+l<h$. On $\cV_a(X)$ these functionals are independent.
Indeed, after restriction to $\cL X$ they are represented by
the products of the nonzero vector polynomial
$\sum_u(\lambda_u|_{\cL X})Z^u$ with $1,Z,\ldots,Z^d$.
This contradicts the codimension bound. The target
$(\pi_{I_h(u)}D_{u+h+1}v)_u$ belongs to $\cV_h(X)$ since
$v\in X$, so a linear prediction exists.

For the common orders take $X_a=E$ in the upper bound and a
coordinate vector entering the flag last in the lower bounds.
\end{proof}

All four bounds are sharp. For scalar blocks with $\cL=\R$ and
$N=2m\ge4$, we have $a=m$. The constant word $1^{2m}$ has
$\delta_{m-1}=m-2$ and orders $1$ and $0$, attaining both lower
bounds. The word $1^{2m-1}0$ has $\delta_m=m-1$. At every order
$h\le2m-2$ the last two targets differ despite identical
preceding blocks. Both orders are therefore $2m-1$.

\begin{proof}[Proof of Theorem~\ref{main}]
Under \eqref{digits} and \eqref{tangent}, part~1 of
Theorem~\ref{rank} gives $\delta_t=o(N)$ uniformly in
$0\le t\le N$, the lengths and the admissible bases.
Now \eqref{twodefects} gives \eqref{orders}, and $E$ minimizes
\eqref{min} precisely when the inequalities in \eqref{all} hold.
\end{proof}

\subsection{Proof of Corollary~\ref{interrec}}
For the sets \eqref{starts}, translates can cross gaps between
intervals. We trim the intervals for column relations and enlarge
them for row relations. Let $D$ bound $\Phi-\rank H$ for the
matrices below at scale $2N$. Inputs may be restricted to $X_h$,
which range over a fixed finite set by Section~\ref{ranksec}.
For the full matrix space only $0,E$ occur.
Put $l=\lceil D\rceil+2$, $d=(sJ+2)l$. We claim that
\begin{equation}\label{finiteorder}
                 \tau(v)-d\le L_b^*(v)\le\tau(v)+d .
\end{equation}
We may assume $d<N$.

\smallskip\noindent\emph{Lower bound.}
Suppose a recurrence holds at $h$ with $h+d<\tau(v)$.
Put $X_0'=X_{h+d}$. Trim the last $l$ positions from each row
interval at $h$, discarding shorter intervals. The resulting
sets $\cR'$ omit at most $sJl$ positions of $\cR(h+d)$.
Every minimizer $P$ at width $h+l$ for $\cR'$ lies in $X_0'$.
Indeed, if $j=\dim P-\dim(P\cap X_0')>0$, then
\[
 f_{\cR'}(P)-f_{\cR'}(P\cap X_0')
 \ge f_{h+d}(P+X_0')-f_{h+d}(X_0')-sJl
 \ge (h+d)j-sJl>(h+l)j .
\]
This contradicts minimality of $P$. Thus $v\notin P$. On the
trimmed intervals the first $l$ translates of the recurrence
are valid and have the same image. As in the proof of
Proposition~\ref{prefixdefect} they are independent modulo
copies of $P$. The rank is at most
$f_{\cR'}(P)+(h+l)(r-\dim P)-l+1=\Phi-l+1<\Phi-D$.

\smallskip\noindent\emph{Upper bound.}
Set $h_0=\tau(v)$, $X=X_{h_0}$ and $h=h_0+d$. Assume $h<N$.
We claim that the columns on $X$ of width $h$ span
$\bigoplus_u\pi_{I(u)}\cL X$ on $\cR(h)$. Otherwise choose a
row functional $\lambda$ vanishing on the columns but nonzero
on this sum. Enlarge the row sets to
$\cR_i^+=\cR_i(h)+[0,l+1)$ and reduce the width to $h-l$.
At most $sJl$ new positions lie outside $\cR(h_0)$. For $P<X$,
\[
 f_{\cR^+}(X)-f_{\cR^+}(P)
 \le h_0(\dim X-\dim P)+sJl\le(h-l)(\dim X-\dim P).
\]
In \eqref{Phi} we may intersect each test space with $X$,
so $\Phi=f_{\cR^+}(X)$. As in Proposition~\ref{prefixdefect},
the $l+1$ translates of $\lambda$ by $0,\ldots,l$ annihilate
the new columns and are independent on the enlarged direct
sum. This contradicts $l+1>D$.
The claim gives a homogeneous prediction for $v\in X$.

For the whole matrix take $h_0=\tau_{\rm all}$ in the upper
bound and a coordinate vector entering last in the lower bound.
This proves both versions of \eqref{finiteorder}.

The number of intervals stays bounded in terms of $J,J_0,r,s$.
Part~2 of Theorem~\ref{rank} therefore gives $D=o(N)$.
Under \textup{(S)} only coordinate spaces occur for the full
matrix space, so \eqref{ratio} and \eqref{rankformula} suffice.
In this case, for full prefixes, comparison of $0$ and $E$ gives
$\tau(v)=\lceil\Lambda\rceil$.\qed

\subsection{Equal lengths}
The largest minimizers of $(1-t)\dim\cL X-t\dim X$, $0\le t\le1$,
give the input flag in the coarse Dulmage--Mendelsohn decomposition
of Hirai and Sakabe \cite{HS}. For its relation to the
Harder--Narasimhan filtration see \cite[Sections 4.1 and 4.3]{IOS}.
With $X^0$ the common kernel and $X^k$ the successive spaces, write
$a_k=\dim X^k-\dim X^{k-1}$ and $d_k=\dim\cL X^k-\dim\cL X^{k-1}$.
The usual slope parameter $d_k/a_k$ corresponds to $t/(1-t)$.
Sampling this flag at $t=h/N$ in Theorem~\ref{main} gives
\begin{equation}\label{flag}
 \lambda_k=\frac{d_k}{a_k+d_k},\qquad
 L_b^*(v)=N\lambda_k+o(N)\quad(v\in X^k\setminus X^{k-1})
\end{equation}
with multiplicity $a_k$ and order zero on $X^0$.

In \eqref{cross} vary the seven parameters independently to
define $\cL$. Their coefficient matrices have ranks
$2,2,1,1,1,1,1$. Each minor in \eqref{G} thus has degree at most
two in $x,y$ separately and at most one in each $c_i$. Its
monomials yield distinct powers of $z$ of degree at most $287$.
Eisenstein's criterion for $1/z$ gives \eqref{G}. In every base
the digit matrices span $\cL$, since a proper span would give a
rational relation among the parameters.

If the third coordinate of $v$ is nonzero, varying $c_1,c_2,c_4,c_5$
gives $\cL(\R v)=F$. As the common kernel is zero, this precludes a
nontrivial simultaneous block diagonal decomposition. In the plane of
the first two coordinates only $U$ maps to a line, and the plane
maps onto a space of dimension three. The least image dimensions
for input dimensions $0,1,2,3$ are therefore $0,1,3,4$.
For large $N$, \eqref{min} gives $0,U,E$ with jumps at
$\lceil N/2\rceil,\lceil3N/5\rceil$. All coordinate vectors
enter at the second jump, proving \eqref{crossorders}.

\subsection{Singular blocks and asymptotically full rank}
The space of skew-symmetric matrices of order three sends a
line onto a plane and a plane onto the whole space, although
every member is singular. To realize this with nonnegative digits, take
\[
 P=\begin{pmatrix}0&a&b_0\\0&0&d\\0&0&0\end{pmatrix},\qquad
 A=\begin{pmatrix}cI_3&P\\cI_3&P^{\mathsf T}\end{pmatrix}.
\]
Let $\cL$ be the space obtained by varying $c,a,b_0,d$
independently. Take $(c,a,b_0,d)=(z,z^4,z^{12},z^{36})$ with
$z=2^{-1/108}$. The coefficient ranks bound the degrees in
\eqref{G} by $3,2,2,2$, respectively. The monomials give distinct
powers of $z$ of degrees at most $107$, so Eisenstein's criterion
for $1/z$ gives \eqref{G}. The pattern persists in every base.

Subtracting the lower block row from the upper leaves
$(0,P-P^{\mathsf T})$. Thus each digit block is singular.
For an input space $X$ let $Z$ be its projection onto the last
three coordinates. The row difference of $\cL X$ has dimension
at least $\dim Z$, and the coefficient of $c$ contributes at
least $\dim X-\dim Z$ dimensions to its kernel. Hence
$\nc\cL=6$ and $\rank H_{h,h}=6h-o(h)$ in every base by
Theorem~\ref{rank}. For odd $h$ the difference block is
skew-symmetric of odd order $3h$, so $\rank H_{h,h}\le6h-1$.
The error in \eqref{exactrank} cannot in general vanish.

\section{Prescribing the field and the rank}\label{lowrank}

The dimensions that enter \eqref{Psi} through a difference
enter the multiplicative exponent through a ratio. We optimize
both expressions on the same matrix.

\subsection{The optimization problem}
Write $H_+(q)=\prod_{j=1}^r\max(1,|q_j|)$. In the normalization
of the introduction, the formula of Breuillard and de Saxc\'e
\cite[Section 3.4, Proposition 6, Theorem 13 and Corollary 3]{BS}
for the singleton $\{A\}$ with $A$ algebraic reads
\begin{equation}\label{BSform}
 \omega^\times(A)=
 \max_{W,I,J}\frac{|I|\dim(D\cap E_J)}{|J|\dim\pi_I G},
\end{equation}
where $W$ is rational, $D=D_W$, $G=G_W$, and $I,J$ are nonempty
sets of output and input indices. Omit zero numerators and read
a positive numerator over zero as $\infty$.

In their pencil the larger list consists of all errors and the
input coordinates outside $J$. Its kernel on $W$ has dimension
$\dim(D\cap E_J)$. The smaller list, the errors on $I$, has
rank $\dim\pi_I G$. In the boxes of \cite[Proposition 6]{BS},
bound the small errors strictly below one and enlarge the constant
in the growing directions. This excludes nonzero lattice points
with zero input. If the denominator vanishes in a retained test,
some rational vector in $W$ has nonzero input and an exact output
coordinate. Clear denominators and take multiples. Conversely,
if $(Aq)_i=p_i\in\Z$ for $0\ne q\in\Z^r$, take
\[
 W=\R(q,p_i e_i)+(0\oplus F_{\{i\}^c}),\qquad I=\{i\},\quad J=[r].
\]
Then $D_W=\R q$ and $\pi_I G_W=0$. In particular, \textup{(S)}
is equivalent to $\omega^\times(A)=1$.

A rational compression $C=YAX$ has positive dimensions, with $X$
a rational injection and $Y$ a rational surjection. Given nonzero
rational spaces $P\le E$, $R\le F^*$, take bases of $P,R$ as the
columns of $X$ and the rows of $Y$, respectively. Write
\begin{align*}
 \mathcal A_k(K)&=\{A\in (K\cap(0,1))^{s\times r}:\rank A=k\},\\
 B_k(P,R)&=\sum_a\min(k,\dim P_a)+\sum_u\min(k,\dim R_u).
\end{align*}
The sums count repetitions.

\begin{theorem}[Simultaneous optima at prescribed rank]
Let $K\subset\R$ be a number field of degree $d$ and
$1\le k\le\min(r,s)$.\label{exponents} Then
\begin{equation}\label{omega}
 \min_{A\in\mathcal A_k(K)}\omega^\times(A)
 =\Omega_d(s,r,k):=
 \begin{cases}
  \infty,&d\le r,\\[2pt]
  \displaystyle\max\left\{1,\frac{s(r-k)}{rk},\frac{s}{d-1}\right\},
       &d>r .
 \end{cases}
\end{equation}
Fix a finite list of rational compressions including the identity
and finite lists of rational input and output spaces. There exists
a minimizer $A$ satisfying both conditions below, with each
entry generating $K$.
\begin{enumerate}
\item Each listed $i$ by $j$ compression $C$ has rank
$k_C=\min(i,j,k)$ and
\[
 \omega^\times(C)=\Omega_d(i,j,k_C),\qquad
 \omega^\times(C^{\mathsf T})=\Omega_d(j,i,k_C).
\]
\item $A$ maximizes $\Psi_A(P,R)$ for every pair of finite
schedules drawn from these lists. The maximum depends on $K$
only through $d$. If all spaces used have dimension less than $d$,
\begin{equation}\label{mixed}
 \Psi_A(P,R)=\max_{A'\in\mathcal A_k(K)}\Psi_{A'}(P,R)
            =\min\{n_P,n_R,B_k(P,R)\}.
\end{equation}
\end{enumerate}
\end{theorem}

Part~2 allows zero spaces and arbitrary multiplicities and order.
It optimizes the arithmetic bound. The actual digit rank may be
larger, as Sections~\ref{gapsection} and~\ref{framesec} show.

For related constructions using field embeddings in ordinary bad
approximation, see \cite[Appendix~A]{FGM}. Here we prescribe both
the field and the rank in a multiplicative problem.

\smallskip\noindent\emph{The universal bounds.}
For $d\le r$, any row together with $1$ gives a rational relation
with nonzero input, hence an infinite exponent. For $d>r$ take
all inputs and outputs in \eqref{BSform}. The spaces $E\oplus F$
and $E\oplus0$ give the first two bounds in \eqref{omega},
omitting a zero numerator. For the third, expand $(e_j,Ae_j)$
in a rational basis of $K$. The resulting $d$ rational vectors
span a space $W$ projecting onto $\R e_j$ and containing
$(e_j,Ae_j)$. Thus $\dim D=1$ and $\dim G\le d-1$. Use $J=\{j\}$
and all outputs. These arguments also apply to compressions.

In \eqref{Psi} take $0$, $E\oplus F$ and $E\oplus0$ to obtain
the upper bound in \eqref{mixed}. For $E\oplus0$ we have
$D=\ker A$, $G=\im A$, so each input or output contributes
at most $k$.

\smallskip\noindent\emph{Rational changes of coordinates.}
The minimum ranks in Proposition~\ref{compressionprofile}
also determine the largest exponent under rational changes
of coordinates. For algebraic $A$ we have
\begin{equation}\label{omegaprofile}
 \Omega_{\rm rat}(A)
 :=\max_{X_0,Y_0,T_0}\omega^\times(Y_0AX_0-T_0)
 =\max\left\{1,\max_{p,q>0}
       \frac{q(p-\rho_A(p,q))}{p\,\rho_A(p,q)}\right\},
\end{equation}
where $X_0,Y_0$ are rational and invertible, $T_0$ is rational
and a zero denominator gives infinity. In particular,
\eqref{Q} is equivalent to $\Omega_{\rm rat}(A)=1$.

Indeed, choose $X,Y,T$ attaining $\rho_A(p,q)$. Complete the
columns of $X$ and the rows of $Y$ to rational bases and place
$T$ in the corresponding block of $T_0$. For the resulting
matrix take $W=E_J\oplus F_{I^c}$ in \eqref{BSform}, with $J,I$
the selected columns and rows. This gives the indicated ratio
whenever its numerator is positive. The ambient test gives one.

For the upper bound assume that the right side is finite.
Apply \eqref{profiletest} to each test of \eqref{BSform} for
the transformed matrix, with $P=E_J$, $R=F_I^*$, $j=|J|$ and
$i=|I|$. By invariance we may use $\rho=\rho_A(p,q)$. The case
$p=0$ gives a zero numerator and $q=0$ gives a ratio at most
one. Otherwise $\rho>0$ and the ratio is at most
\[
       \frac{i(p-\rho)}{j(i-q+\rho)}
       \le\frac{q(p-\rho)}{p\rho},
\]
since $p\le j$ and $(i-q)(q-\rho)\ge0$.

\subsection{Choosing the conjugate subspaces}
A rational subspace meets all conjugate kernels in the same
dimension. We may therefore bound the smallest intersection
dimension. The same holds for images and graphs.
\begin{lemma}\label{planes}
For any finite list of rational compressions there exists
$A\in\mathcal A_k(K)$ with all entries generating $K$ and with
each compression $C$ of size $q$ by $p$ having rank $l=\min(p,q,k)$.
One can require the following inequalities simultaneously.
\begin{align}
 \dim(U\cap\ker C)&\le(1-l/p)\dim U &&(p<d),\label{kernelplane}\\
 \dim(V\cap\im C)&\le(l/q)\dim V &&(q<d).\label{imageplane}
\end{align}
Here $U\le\R^p$ and $V\le\R^q$ range over all rational spaces.
If $p,q<d$ and $k\ge pq/(p+q)$, one can also require
\eqref{ss} for $C$. The same assertions hold simultaneously
for any prescribed finite list for $A^{\mathsf T}$.
\end{lemma}
\begin{proof}
Factor $A=UV$, temporarily using $U,V$ for matrices of sizes
$s$ by $k$ and $k$ by $r$. Let the $d$ conjugate pairs vary
independently over $\CC$. For each compression, the map
$(U,V)\mapsto(YU,VX)$ is onto. Thus maximal rank in each copy
defines a nonempty Zariski open set. By irreducibility we may
impose finitely many such open conditions simultaneously.

\smallskip\noindent\emph{The incidence condition.}
For $d$ planes $S_\sigma$ of dimension $a$ in $\CC^n$ consider
\begin{equation}\label{planebalance}
  \min_\sigma\dim(T\cap S_\sigma)\le (a/n)\dim T
                             \qquad(T\le\CC^n).
\end{equation}
Replacing the minimum by a weighted average gives the semistability
test for configurations of planes \cite[Theorem 2.2]{Hu}. The
minimum allows different distributions on the same $d$ copies.

Condition \eqref{planebalance} is open. For fixed $\dim T$,
failure is the projection of a closed incidence variety along
a projective Grassmannian, hence closed \cite{Proper}. To prove
nonemptiness, it suffices to choose at most $d$ coordinate
$a$-planes with a distribution selecting each axis with probability
$a/n$. Project $T$ injectively onto $\dim T$ coordinates. Then
$\dim(T\cap S_\sigma)$ is bounded by the number of selected axes
among these coordinates. Take expectations and repeat planes
to fill unused copies.

For kernels and images take all cyclic shifts of a coordinate
set of the required size. The ambient dimension is less than $d$
and each such plane is realizable. This gives \eqref{kernelplane} and
\eqref{imageplane} upon specialization. For graphs take
$n=p+q$, $a=p$ and mark the $q$ output axes. We must bound
both the support size and the number of marked axes per plane.

\smallskip\noindent\emph{Selecting the axes.}
Mark $b_0$ of $n$ coordinates. For $0<a<n$ there is a distribution
on at most $\max(a,n-a)+1$ subsets of size $a$, with inclusion
probability $a/n$ for each coordinate and either $\lfloor\mu\rfloor$
or $\lceil\mu\rceil$ marked coordinates per set, where $\mu=ab_0/n$.

Complementing reduces to $a\le n/2$. Choose an $a$-set with
marked count $c$ nearest to $\mu$. This is possible since the
feasible counts form an integer interval bracketing their mean.
Give this set mass $a/n$ and recurse on the remaining $n-a$
coordinates with the remaining mass. The new mean
$\mu+a(\mu-c)/(n-a)$ still lies between $\lfloor\mu\rfloor$ and
$\lceil\mu\rceil$. If $n=2a$, take the complement. Otherwise the
support has size at most $2+\max(a,n-2a)\le n-a+1$ by induction.

For $b_0=q$ this gives at most $\max(p,q)+1\le d$ planes, each
with at most $\lceil pq/(p+q)\rceil\le k$ output axes. Each is a
limit of graphs of maps of rank at most $k$. Send the omitted
inputs bijectively to large multiples of the selected outputs
and all other inputs to zero. Perturb to rank $l$ if necessary.
Openness gives graphs satisfying \eqref{planebalance}. For
conjugate graphs and rational $T$ this is \eqref{ss}, since
$\dim E_C(T)=\dim T-\dim(T\cap\operatorname{graph}C)$.

\smallskip\noindent\emph{Specialization to $K$.}
Impose all conditions in both orientations on the same factors.
Also require each entry of $A$ to have distinct values in the $d$
copies, again a nonempty open condition. Expand the factor entries
in a fixed rational basis of $K$. The embedding matrix is invertible,
so the pullback is nonempty and Zariski open. Rational points
avoiding a proper complex algebraic subset are dense in every
real box. We can therefore also require all entries of the product
in the given real embedding to lie in $(0,1)$, a nonempty real
open condition. Distinct conjugates ensure that each entry
generates $K$.
\end{proof}

\subsection{A common affine bound}
To sum the ratio estimates with arbitrary multiplicities, we
separate the input and output terms. Fix a rational $W$, write
$D=D_W$, $G=G_W$ and put
\[
 x_P=\frac{\dim(D\cap P)}p,\quad y_R=\frac{\dim(R|_G)}q,\quad
 a_p=(1-k/p)_+,\quad b_q=\min(1,k/q),
\]
where $p=\dim P>0$, $q=\dim R>0$. A single line separates
the points $(a_p,x_P)$ from the points $(b_q,y_R)$.

\begin{lemma}\label{affine}
Suppose all spaces in the lists of Theorem~\ref{exponents}(2)
have dimension less than $d$. Impose Lemma~\ref{planes} in both
orientations on the corresponding compressions, including those
with one side unrestricted. For each rational $W$ there are
$0\le\lambda\le\mu\le1$ such that
\begin{equation}\label{line}
 x_P\le L(a_p),\qquad y_R\ge L(b_q),\qquad
 L(t)=(1-t)\lambda+t\mu
\end{equation}
for all nonzero $P,R$ on the lists.
\end{lemma}
\begin{proof}
If $a_p\le b_q$, then $k\ge pq/(p+q)$. Hence \eqref{ss} for
the compression gives $x_P\le y_R$ as in \eqref{ratio}.

\smallskip\noindent\emph{One output space.}
Fix $R$. If $q\le k$, then $b_q=1$ and $L\equiv y_R$ works.
Otherwise let the rows of $Y$ form a rational basis of $R$.
Put $C=YA$, $W'=(1\oplus Y)W$ and
\[
 T=\{x:(x,0)\in W'\},\quad V=\operatorname{pr}_2 W',\quad
 h=\dim CT,\quad v=\dim V .
\]
Here $T,V$ are rational and $\rank C=k$. The map $C$ sends
$D\cap P$ into $V\cap CP$ with kernel contained in
$T\cap P\cap\ker C$. Thus
\[
 p x_P\le z+\dim(V\cap CP),\qquad z=\dim(T\cap P\cap\ker C).
\]
Applying \eqref{kernelplane} and \eqref{imageplane} to $C|_P$ gives
$pz\le(p-k)_+\dim(T\cap P)\le(p-k)_+(h+z)$ and
$\dim(V\cap CP)\le\min(p,k)v/q$. Hence
\begin{equation}\label{oneinput}
            x_P\le(1-a_p)v/q+a_p h/k .
\end{equation}
Also $YG=E_C(W')$ contains $CT$, and its image modulo $CE$ is
the projection of $V$. Now \eqref{imageplane} for $C$ gives
\[
 qy_R\ge h+v-\dim(V\cap CE)\ge h+(1-k/q)v .
\]
If $v/q\le h/k$, take these as the endpoints of $L$. Otherwise
the same line is decreasing, so $x_P\le y_R$ for $a_p\ge b_q$
as well. The constant $L\equiv y_R$ then works.

\smallskip\noindent\emph{All pairs.}
Transposition and signed orthogonal complementation of $W$ send
$(x_P,y_R,a_p,b_q)$ to $(1-y_R,1-x_P,1-b_q,1-a_p)$.
Thus $L(t)=1-L'(1-t)$, with $L'$ obtained by transposition,
works for one input and all outputs.

Each inequality in \eqref{line} defines a convex subset of
$0\le\lambda\le\mu\le1$. Any three are feasible by the two cases
above, or by a constant if all are of one kind. Apply the planar
Helly theorem \cite{Helly}.
\end{proof}

\subsection{Proof of Theorem~\ref{exponents}}
For the sublists of spaces of dimension less than $d$,
collect the compressions required by Lemma~\ref{affine}. Add every
nonempty coordinate submatrix of each prescribed $C$ and its
transpose, including the full matrices.

\smallskip\noindent\emph{Maximization in all degrees.}
In the independent copies of Lemma~\ref{planes} impose one further
open condition. For fixed $\dim W$ and each copy $A_i$, record
\[
 \dim(P\cap D_i(W)),\qquad \dim R-\dim(R|_{G_i(W)})
\]
for the original lists. Only finitely many arrays occur. For a
given array, the existence of one complex $W$ meeting all these
lower bounds is closed in the factors. Indeed, intersection
dimension and matrix rank give closed incidence conditions.
Project along the Grassmannian as in Lemma~\ref{planes}.

Avoid all the resulting proper closed sets. Every array realized
by the chosen tuple can then be matched or exceeded for every
other tuple. The objective summed over copies in
Proposition~\ref{conj} decreases as the entries increase,
regardless of multiplicity. Its minimum is therefore largest
for the chosen tuple. Intersect the open conditions and specialize
as in Lemma~\ref{planes}. Dividing by $d$ gives $\Psi_A$ by
Proposition~\ref{conj}. The optimum depends only on $d$, since
the complex parameter space and incidence conditions do.

\smallskip\noindent\emph{Spaces of dimension less than $d$.}
Sum \eqref{line} with weights $p$ on inputs and $q$ on outputs.
The objective in \eqref{Psi} is at least
\[
 (1-\mu)n_P+\lambda n_R+(\mu-\lambda)B_k(P,R).
\]
This convex combination and the three upper bounds give \eqref{mixed}.

\smallskip\noindent\emph{The exponents.}
For an $i$ by $j$ compression $C$, the exponent is infinite if
$d\le j$. For $d>j$ apply Lemma~\ref{affine} to $C$ at rank $k_C$
with coordinate spaces of dimensions $p,q<d$. The rank parameters
in Lemma~\ref{planes} agree since $p\le j$, $q\le i$.
For $x_P>0$, \eqref{line} gives $y_R>0$ and
\[
 \frac{x_P}{y_R}\le\max\{1,a_p/b_q\}
      =\max\left\{1,\frac{q(p-k_C)}{pk_C}\right\}.
\]
Indeed $L$ is nondecreasing and $L(t)/t$ is nonincreasing for
$t>0$. If $q\ge d$, retain $d-1$ outputs. This cannot increase
the error dimension, so the full ratio is at most $q/(d-1)$
times the restricted ratio, giving
\[
             \max\left\{\frac{q}{d-1},\frac{q(p-k_C)}{pk_C}\right\}.
\]
Thus \eqref{BSform} gives at most $\Omega_d(i,j,k_C)$, also
for $C=A$. Transpose for the other bound.\qed

Consequently \textup{(S)} is attainable at rank $k$ over $K$
exactly when $d>\max(r,s)$ and $k\ge\lceil rs/(r+s)\rceil$.

\subsection{Rectangular truncations}
Recall that $\Psi_A(h,m)$ uses $h$ full inputs and $m$ full outputs.
\begin{corollary}\label{rectangular}
If $d>\max(r,s)$, every simultaneous minimizer for $A$ and
$A^{\mathsf T}$ in \eqref{omega} satisfies
\begin{equation}\label{rectangle}
 \Psi_A(h,m)=\min\{rh,sm,k(h+m)\}\qquad(h,m\ge0).
\end{equation}
For equal sides, in every degree $d\ge2$ one has
$\max_{A\in\mathcal A_k(K)}\Psi_A(h,h)=h\min(r,s,2k)$.
\end{corollary}
\begin{proof}
Write $x=\dim D$, $y=\dim G$. For $k\ge rs/(r+s)$ the first
assertion follows from \eqref{ratio}. For smaller $k$ use
\eqref{BSform} on the full matrix in both orientations. This gives
\[
           y\ge\frac{kx}{r-k},\qquad
           r-x\ge\frac{k(s-y)}{s-k}.
\]
The lower boundary joins $(0,0),(r-k,k),(r,s)$, attained by
$W=0,E\oplus0,E\oplus F$, respectively. Minimizing $h(r-x)+my$
gives \eqref{rectangle}.

For equal sides impose $\rank(A_j-A_i)=\rho=\min(r,s,2k)$ on
two conjugates in Lemma~\ref{planes}. This open condition is
nonempty. Take rectangular diagonal matrices of rank $k$ whose
supports have union of size $\rho$ and whose entries differ on
the overlap. For rational $W$, all conjugate dimensions are $x,y$,
and $(A_j-A_i)D_i(W)\subseteq G_j(W)$ by Proposition~\ref{conj}.
Thus $r-x+y\ge\rho$. The upper bounds in \eqref{introcap}
give equality at the minimum.
\end{proof}

In degree two let $\sigma$ be the nonidentity embedding. Then
\begin{equation}\label{quadratic}
 \Psi_A(h,m)=\min(h,m)\rank(A-A^\sigma).
\end{equation}
Indeed the minimum over $X_1,X_2$ in Proposition~\ref{conj} splits
into two independent copies of
$\min_X\{h(r-\dim X)+m\dim((A-A^\sigma)X)\}$.
The choices $X=E$ and $X=\ker(A-A^\sigma)$ give the two bounds,
and rank-nullity proves the reverse inequality. Thus the maximum
is $\min(h,m)\min(r,s,2k)$. For $r=k=1$, $s=2$, $h=2m>0$ it is
$m$, whereas the three costs in \eqref{mixed} would give $2m$.

\smallskip\noindent\emph{Two examples of order five.}
For $r=s=5$, $k=2$ and $d\ge6$, both minimum exponents are $3/2$.
Every simultaneous minimizer satisfies
$4h-o(h)\le\rank H_{h,h}\le5h$ in every base.

Over $K=\Q(\sqrt2)$ put
\[
 U=\begin{pmatrix}1&1\\1&2\end{pmatrix},\qquad
 V=\frac{1+\sqrt2}{16}\begin{pmatrix}1&\sqrt2\\ \sqrt2&2\end{pmatrix}.
\]
Although $\rank V=1$, its first decimal digit matrix
$\left(\begin{smallmatrix}1&2\\2&3\end{smallmatrix}\right)$ is
invertible. Duplicate the first row and first column of $U\otimes V$
to form $A$. Each entry lies in $(0,1)$ and generates $K$.
We have $\rank A=2$ and $\rank(A-A^\sigma)=4$ since
$V-V^\sigma=(\sqrt2/8)U$. Both exponents are infinite.
The repetitions persist digit by digit, so \eqref{quadratic}
and Theorem~\ref{rank} give, uniformly in $b$,
\[
       4\min(h,m)-o(h+m)\le\rank H_{m,h}\le4\min(h,m).
\]

\subsection{An explicit matrix for all rational observations}
\begin{proposition}\label{allcompressions}
If $d>k(r+s-k)$, there is an explicit $A\in\mathcal A_k(K)$
for which both parts of Theorem~\ref{exponents} hold for all
rational compressions and all finite rational schedules at once.
In fact for every rational compression of size $q$ by $p$ and
every rational $q$ by $p$ matrix $T$,
\begin{equation}\label{shifted}
                  \rank(YAX-T)\ge\min(p,q,k).
\end{equation}
\end{proposition}
\begin{proof}
Translate a primitive element of $K$ by a positive integer so
that $z>0$ and every $z^a$, $1\le a\le r+s-1$, generates $K$.
Only finitely many shifts can make the $a$th powers of two distinct
conjugates coincide. Put
\[
 B_{ij}=\sum_{\ell=1}^k\frac{1}{(i+\ell)(\ell+j)},\qquad
 A(t)_{ij}=cB_{ij}t^{i+j-1},\qquad A=A(z),
\]
with $c>0$ rational and small enough that all entries lie in
$(0,1)$. The Cauchy determinant formula \cite[(2.7)]{Cauchy}
and Cauchy--Binet give $B$ and $A$ rank $k$ and positive minors
of every order up to $k$.

We adapt the diagonal weights of Forbes, Saptharishi and Shpilka
\cite[Lemma 3.10]{FSS} to two-sided compression and translation.
By rational basis changes, give the rows of $Y$ distinct last
pivots $i$ and the columns of $X$ distinct last pivots $j$.
Normalize these pivots to one and transform $T$ accordingly.
The corresponding entry of $YA(t)X-T$ has leading term
$cB_{ij}t^{i+j-1}$.

Choose $l=\min(p,q,k)$ pivots on each side, indexed by $I,J$.
All permutation terms have the same degree bound
$\sum_{i\in I}i+\sum_{j\in J}(j-1)$. The coefficient there is
$\pm c^l\det B_{I,J}\ne0$. Since the degree is at most
$l(r+s-l)\le k(r+s-k)<d$, evaluation at $z$ gives \eqref{shifted}.
Section~\ref{robustsec} treats vanishing coefficient minors.

For any rational $W$ and any pair $P,R$ with $x_P>0$, $y_R<1$,
apply \eqref{profiletest}. For some $p'\le p$, $q'\le q$ and
$\rho=\rho_A(p',q')$ we have
\[
             p x_P\le p'-\rho,\qquad q y_R\ge q-q'+\rho .
\]
Thus $\rho<\min(p',q')$, so \eqref{shifted} forces $\rho\ge k$.
Hence $x_P\le a_p$ and $y_R\ge b_q$. If such a pair exists, fix
its output to treat all inputs with $x_P>0$ and its input to treat
all outputs with $y_R<1$. This gives \eqref{line} with $L(t)=t$.
Otherwise $L=0$ or $L=1$ works. Summing gives \eqref{mixed}.
Since \eqref{shifted} passes to compressions with their own rank
parameters and to transposes, the same ratio argument gives the
exponent assertions. Each entry generates $K$ by construction.
\end{proof}

\smallskip\noindent\emph{Comparison with the real rank locus.}
For real factors $U,V$, each test \eqref{shifted} holds almost
everywhere. Indeed, the compressed factors vary freely, and
scaling a product of maximal rank gives a shifted minor that is
a nonzero polynomial. By the factor parametrization each open
chart of the rank $k$ locus is Zariski dense in the variety of
rank at most $k$. The countably many tests hold almost everywhere
on each chart, as do the maximal rank conditions on both lists
of forms in \cite[Theorem 13]{BS} for every rational $W$ and
coordinate pair. The pencil formula and the ratio argument thus
give generic exponent $\max\{1,s(r-k)/(rk)\}$. On the countable
set of points over $K$, the degree may impose the additional
term $s/(d-1)$ in \eqref{omega}.

\subsection{Equal prefix lengths}
\begin{corollary}\label{bandcor}
If $d>\max(r,s)$ and $k<rs/(r+s)$, simultaneous minimizers for
$A$ and its transpose satisfy, when all $N_i=N$,
\begin{equation}\label{band}
 \frac{k}{r}N-o(N)\le L_b^*(v)\le
                     \left(1-\frac{k}{s}\right)N+o(N)
\end{equation}
uniformly in all bases and nonzero directions, also for the whole
matrix.
\end{corollary}
\begin{proof}
For any real $A\in[0,1)^{s\times r}$ with finite
$\omega=\omega^\times(A)$, a column dependence at height $m$
and width $h$, with $m,h\le N$, implies $sm\le\omega rh+o(N)$.
Indeed, in coordinate bases Lemma~\ref{filter} gives
$q=\sum_l e_l Q_l(b)\ne0$ with $H_+(q)\le b^{rh+O(w)}$ and
product of errors at most $b^{-sm+O(w)}$, where
$w=O(E_b(N))$, $E_b(N)=\sqrt{N(1+\log_b N)}$.
For each $\epsilon>0$ the product is at least
$c_\epsilon H_+(q)^{-\omega-\epsilon}$, since a zero factor
would recur on multiples. Let $\epsilon\to0$.

Apply this implication to a differenced affine relation of
height $N-h-1$ and width $h+2$. For the upper bound apply it
to the transpose, since full row rank of the homogeneous
system suffices for all targets. With
$\omega'=\omega^\times(A^{\mathsf T})$ we obtain
\[
 \frac{s}{s+r\omega}N-o(N)\le L_b^*(v)
        \le\frac{s\omega'}{r+s\omega'}N+o(N).
\]
This gives \eqref{band}. For $\omega=\omega'=1$ the equal-length
prefix formula holds for every such real $A$.
\end{proof}

\section{A strict gap at simultaneous minimizers}\label{gapsection}

For $d>n$ and $2k<n$, Corollary~\ref{rectangular} gives
$\Psi_A(N,N)=2kN$ at every simultaneous minimizer of order $n$
and rank $k$. To exceed this bound we prescribe equalities among
entries while keeping \eqref{BSform} under control on every
coordinate submatrix in both orientations.

\subsection{A cancellation criterion}
In base $b$ we combine $g_b$ diagonal blocks of order $M_b$ with
weights $\eta_e$. Off the diagonal, equal entries cancel digit
by digit. On the diagonal the entries $b^{j_e}\alpha$ turn
$\sum_e\eta_e Z^{j_e}$ into a polynomial in the forward shift
on the digits of $\alpha$.

\begin{theorem}[A criterion for cancellation]\label{transfer}
Fix positive integers $n,k$ and a number field $K\subset\R$ of
degree $d>n$. For each base $b$ in a finite nonempty set
$\mathcal B$, choose integers
$g_b\ge6$ and $M_b$ such that
\begin{equation}\label{transfercost}
     2g_b k<M_b\le k^2/16,\qquad \sum_{b\in\mathcal B}g_b M_b\le n.
\end{equation}
For each $b$ suppose the following rational data exist.
\begin{enumerate}
\item There is an $M_b$ by $R_b$ matrix $X$ with
$1\le R_b<k/2$ such that for every set $T$ of rows
\begin{equation}\label{transferdef}
       |T|(R_b-\rank X_{T,*})\le k^2/4 .
\end{equation}
\item For $1\le e\le g_b$ there are invertible matrices $C_e$
of order $R_b$, weights $\eta_e$ and shifts $j_e\in\{0,1,2\}$.
Writing $K_e=XC_eX^{\mathsf T}$, we have
\begin{align}
 (K_e)_{xx}&=2b^{j_e}-1,\qquad
       \sum_e\eta_e Z^{j_e}=(Z-1)(Z-b),\label{transdiag}\\
 \sum_{e:(K_e)_{xy}=v}\eta_e&=0\qquad(x\ne y,\ v\in\R).
                                                   \label{transoff}
\end{align}
\end{enumerate}
Then some $A\in\mathcal A_k(K)$ of order $n$ has every entry
generating $K$ and satisfies
\begin{align}
 \omega^\times(A)=\omega^\times(A^{\mathsf T})
     &=\Omega_d(n,n,k)=(n-k)/k,\label{gapexps}\\
 \Psi_A(h,m)&=\min\{nh,nm,k(h+m)\},\label{gapcost}\\
 \rank H_{m,h}(A;b)&\ge (M_b/g_b)\min(h,m)-o(h+m)
                           \quad(b\in\mathcal B).\label{gapdigits}
\end{align}
In particular,
\begin{equation}\label{gapratio}
 G_b(A)=\liminf_{N\to\infty}\frac{\rank H_{N,N}(A;b)}{\Psi_A(N,N)}
                   \ge \frac{M_b}{2g_b k}>1 .
\end{equation}
\end{theorem}

The common factor $X$ enforces \eqref{transoff} at small rank.
We use \eqref{transferdef} only when one block supplies so many
columns of a submatrix that a nonsingular minor may require
more than $k-R_b$ of them.

\subsection{The factorization}
Write
\[
 g=\max_b g_b,\qquad L_b=k-R_b,\qquad L=\min_b L_b,\qquad
 \lambda=(n-k)/k .
\]
We shall use the consequences
\begin{equation}\label{frameslack}
 k>32g,\qquad n>2g^2k\ge72k,\qquad L>k/2,\qquad M_b\le n/6
\end{equation}
of \eqref{transfercost}. We suppress $b$ when working with one base.

For each $b$ take independent matrix parameters $U,V$ of sizes
$M_b$ by $L_b$ and $L_b$ by $M_b$. With $F_0=UV$ and
$D_0=\operatorname{diag}((F_0)_{xx})_x$, the unscaled blocks are
\begin{equation}\label{frameblock}
 B_e=F_0+D_0 K_e=W_b Z_e,\quad
 W_b=[\,U\ \ D_0 X\,],\quad
 Z_e=\begin{pmatrix}V\\ C_e X^{\mathsf T}\end{pmatrix}.
\end{equation}
Thus $(B_e)_{xx}=2b^{j_e}(F_0)_{xx}$. Each label $e$ records its
base $b(e)$ and position. Choose independent $S_e\in\operatorname{GL}_k$.
Stack $W_{b(e)}S_e$ vertically and concatenate $S_e^{-1}Z_e$
horizontally, adding $n-\sum_b g_bM_b$ free rows and columns,
respectively. The product $C$ has rank at most $k$ and diagonal
blocks $B_e$. For nonzero scalars put
\begin{equation}\label{family}
 A_{ex,fy}=\tau\,\gamma_e\gamma_f^{-1}
             \xi_{b(e),x}\zeta_{b(f),y} C_{ex,fy}.
\end{equation}
Extra rows and columns have individual multipliers. Position
$(x,y)$ in each diagonal block for $b$ has the same multiplier
$\tau\xi_{b,x}\zeta_{b,y}$.

To obtain a nonempty real open set with entries in $(0,1)$,
take $S_e=I$ and assign distinct integers to the pairs $(b,x)$.
For row and column integers $u,v$ use the following first three
coordinates in the corresponding row of $U$ and column of $V$,
\[
             (1+C_0u^2,-2C_0u,1),\qquad
             (1,v,C_0v^2)^{\mathsf T}
\]
and set the remaining coordinates to zero. The pairing is
$1+C_0(u-v)^2$ and $D_0=I$. All other contributions are independent
of $C_0$, even for different $R_b$. For $u=v$ the entry is
$2b^{j_f}$. For $u\ne v$ take $C_0$ large. Extra rows and columns
may copy prescribed factors. Set all multipliers to one except
for a sufficiently small $\tau>0$.

\subsection{Minors and coordinate limits}
In either orientation of $C$, call a set of columns admissible
if its local index set $T$ in each block for $b$ satisfies
\begin{equation}\label{frameadmissible}
                 |T|\le L_b+\rank X_{T,*}.
\end{equation}
Admissible rows use at most $L$ indices per block. Extra indices
are unrestricted. Here \emph{generically} means on a nonempty
Zariski open subset of the irreducible complex parameter space.

\begin{lemma}\label{mixedminors}
In either orientation, every square submatrix of order at most
$k$ with admissible rows and columns is generically nonsingular.
\end{lemma}
\begin{proof}
Every minor of $B_e$ of order at most $L$ is generically nonzero.
For order one use positivity. For order $\ell\ge2$, match the
chosen rows and columns without fixed points by aligning common
indices and shifting the columns cyclically. The resulting partial
permutation matrix has rank $\ell\le L$, so we can take it as
$F_0$. Then $D_0=0$.

A set $T$ satisfying \eqref{frameadmissible} is generically
independent in either factor. For columns of $Z_e$ use the freedom
of $V$ and invertibility of $C_e$. For rows of $W_b$ take
generic $U$ and choose the columns of $V$ to give $D_0=I$.
On $T$ the columns of $U$ supply the missing dimensions modulo
the columns of $X$. Impose all these open conditions at once.

Fix a minor of order $\ell$ as in the lemma. Its prescribed
diagonal blocks have maximal rank, since their smaller dimension
is at most $L$. Reduce each by row and column operations to a
padded identity. Match the remaining rows and columns bijectively.
Every pair lies outside the prescribed blocks, since no block
has both unmatched rows and unmatched columns. Undoing the
operations gives an invertible completion.

Factor this completion through dimension $k$, padding with zeros.
In each block the original and new factors give independent lists
of covectors and vectors with the same pairings. An invertible
change of coordinates carries one pair of lists to the other,
acting contragrediently on covectors. Indeed, identify the vector
spans by their lists. This respects the maps to the common space
of covector values. Extend the identification on their kernels,
then lift a basis complementary to the common image of the spans.
The resulting $S_e$ realize the completion. Assign extra rows and
columns directly from its factors and intersect the finitely many
open conditions.
\end{proof}

Call an $i$ by $j$ submatrix with $i,j>0$ a \emph{slice}.
A coordinate $j$-plane in $\CC^j\oplus\CC^i$ omits $\ell$
input axes and includes $\ell$ output axes. We approximate
such planes by graphs of the slice.

\begin{lemma}\label{exposed}
Give the rows and columns respective weights
\begin{equation}\label{weightslink}
 r_{ex}=u_e+v_{b(e),x},\qquad s_{fy}=-u_f+w_{b(f),y}
\end{equation}
and assign independent weights to the extra indices. Suppose
the weights are distinct on each side. If $1\le\ell\le\min(i,j,k)$
and the top $\ell$ indices on each side are admissible, the plane
omitting the top $\ell$ inputs and including the top $\ell$ outputs
is a limit of graphs of the slice. So is the input plane.
\end{lemma}
\begin{proof}
Fix $C$ as in Lemma~\ref{mixedminors}. In \eqref{family} take
$\gamma_e=z^{u_e}$, $\xi_{b,x}=z^{v_{b,x}}$, $\zeta_{b,y}=z^{w_{b,y}}$
and $\tau=z^\beta$, and similarly for the extra indices.
Up to sign the Pl\"ucker coordinates of the graph are the minors
of the slice, including the empty minor. In order $l$ the
largest possible exponent of $z$ is
\[
            l\beta+\sum_{a=1}^l(r_{(a)}+s_{(a)}),
\]
with both lists decreasing. Choose $\beta$ to make the increments
positive through $\ell$ and negative thereafter. The unique
leading term is nonzero by Lemma~\ref{mixedminors}. Let
$z\to+\infty$. For the input plane take $\tau\to0$ with the
other parameters fixed.
\end{proof}

\subsection{Balancing the coordinate limits}
We need a support of size at most $n+1$ since $d$ may be
as small as $n+1$.

\begin{lemma}\label{balancegap}
For each slice in either orientation, put $\delta=i/(i+\lambda j)$.
There is a distribution on at most $n+1$ coordinate limits of
its graphs that includes each axis with probability at most $1-\delta$.
\end{lemma}
\begin{proof}
We first omit $\ell$ inputs with equal marginals, then choose
$\ell$ outputs from disjoint alternatives. Finally we mix these
planes with the input plane and reduce the support. Set
\begin{equation}\label{frameell}
 z=\delta j,\qquad
 \ell=\begin{cases}
      \min(i,j,L),&z\le L,\\
      \lceil z\rceil,&z>L .
              \end{cases}
\end{equation}
Since $1/z=1/j+\lambda/i$, we have $z\le\ell\le\min(i,j,k)$.
If $\ell>L$, then
\begin{equation}\label{framebig}
 i>\lambda L>49n/100,\qquad z/\ell>98/100.
\end{equation}
Indeed $L>k/2$ and $n>72k$, while $z>L\ge97$ by
\eqref{frameslack}.

\smallskip\noindent\emph{Balanced input blocks.}
Let $j_f$ count the inputs in block $f$, treating extra indices
as singletons. Suppose $j_f\le Lj/\ell$ for all $f$, as holds
when $\ell\le L$. The vector $(\ell j_f/j)_f$ lies in
\[
     0\le h_f\le\min(j_f,L),\qquad \sum_f h_f=\ell.
\]
Every vertex is integral. Two fractional coordinates admit
opposite perturbations, and the sum precludes just one.
Choose integer counts $h_f$ with these means. Independently,
order the local columns uniformly at random, using one order
per base. Take the first $h_f$ available in each block. Each
input is chosen with probability $\ell/j$.

In \eqref{weightslink} choose $w_{b,y}$ in these orders and
set the offsets $-u_f$ so that exactly the selected columns have
positive weights. Small perturbations make the $u_f$ distinct
and the column weights distinct.

\smallskip\noindent\emph{A predominant input block.}
Otherwise a unique block for some base $b$ has
$j_0>Lj/\ell>j/2$ inputs. Then $\ell>L$ and
$j_0\le\min(k^2/16,n/6)$, so $j<n/3$. Using
$k-z\ge kz(1/j-1/n)$ and $\ell<z+1$ gives
\begin{equation}\label{frameend}
 j_0(k-\ell)>
       \frac{98}{100}\, kL\cdot\frac23-\frac{k^2}{16}
       >\frac{k^2}{4}.
\end{equation}
Thus $j_0>\ell$ since $\ell(k-\ell)\le k^2/4$.
For $0\le h\le\ell$ we claim that admissible $h$-subsets of
this block admit a distribution with all marginals $h/j_0$.

First, for any $m$-set $T$ of its inputs,
\begin{equation}\label{frameprefix}
                L_b+\rank X_{T,*}\ge hm/j_0 .
\end{equation}
This is immediate for $\ell m/j_0\le L_b$. Otherwise put
$a=m/j_0$. Since $\ell a>L_b>k/2$, $t(k-\ell t)$ decreases
on $[a,1]$, so
\[
            m(k-\ell a)\ge j_0(k-\ell)>k^2/4 .
\]
Now use \eqref{transferdef} and $L_b+R_b=k$.

Give the $j_0$ positions arbitrary real weights. Scan them in
decreasing order, accepting each position allowed by
\eqref{frameadmissible} until $h$ have been chosen. In every
prefix $T$ of length $m$ the count is
$\min(h,m,L_b+\rank X_{T,*})$. Indeed, rejection before reaching
$h$ means that the row is in the span of the chosen rows and
the allowance of $L_b$ dependent rows is exhausted. The count
is therefore at least $hm/j_0$ by \eqref{frameprefix}, with
equality at $m=j_0$. By summation by parts the selected incidence
vector has weight at least that of the constant vector $h/j_0$.
Separation puts this constant vector in the convex hull of the
admissible incidence vectors, proving the claim.

Let $t=j-j_0$ count the outside inputs. If $t=0$, take $h=\ell$.
Otherwise put $s=\min(t,L)$. With probability $\ell t/(js)$ take
$s$ outside and $\ell-s$ inside, and otherwise take all $\ell$
inside. This probability is at most one, since for $s=L$ we have
$\ell t/j<\ell-L<L$.

When all or none of the outside inputs are chosen, use the claim
inside and put the chosen set first in the local order. If
$s<t$ and we take $s=L$ outside, use the preceding rounding
argument with means $Lj_f/t$ outside and select the first
$\ell-L\le L$ available inside in the same local order.
All conditional marginals are uniform within each group.
Each outside marginal is $\ell t/(js)\cdot s/t=\ell/j$,
and the total count gives the same marginal inside.

\smallskip\noindent\emph{Output choices.}
With the $u_e$ fixed, spacing the $v_{b,x}$ farther apart than
the spread of the $u_e$ lets us order the row groups $(b,x)$
arbitrarily. Each group has at most $g$ rows, one per block at
most. Extra rows are singletons. We need
\[
                   B=\left\lceil i/(\lambda\ell)\right\rceil
\]
alternatives for the top $\ell$ rows on disjoint sets of groups,
fixed independently of the input choice.

If $\ell\le L$, any $\ell$ rows are admissible. For $B>1$ collect
groups until they supply at least $\ell$ rows and repeat on unused
groups. There are enough since $B<2i/(\lambda\ell)$ and
$B(\ell+g-1)\le Bg\ell<i$. Put the desired groups first.

If $\ell>L$, \eqref{framebig} gives $B\le3$. Even after reserving
$2(\ell+g-1)$ rows, more than $n/3$ remain by \eqref{frameslack}.
If nonsingleton groups supply $\ell$ rows, collect them up to
the first such point. This uses at most $\ell+g-1$ rows. The
first $\ell$ meet at most $\lceil\ell/2\rceil\le L$ groups,
so no block exceeds the cap.

Otherwise take all nonsingleton groups and complete the selection
with singletons. The groups taken use at most $\ell/2$ rows per
block. Capping the available counts at $L$ leaves enough rows.
Two saturated blocks suffice, and if only one saturates there
are more than $n/6>k$ rows outside it.

\smallskip\noindent\emph{Probabilities and support.}
With probability $p_*=\delta j/\ell$ combine the chosen inputs
with an independent uniform output alternative. Otherwise take
the input plane. The omission probability of each input is
$\delta$. Each output occurs with probability at most
$p_*/B\le1-\delta$ since $p_* /(1-\delta)=i/(\lambda\ell)$.
Lemma~\ref{exposed} realizes all these planes as limits.

If $\ell=j$, the omitted set is fixed and $B+1\le n+1$ planes
suffice. Otherwise record the incidence vector of omitted inputs
and $B-1$ indicators for the output alternative, conditional on
a nontrivial choice. The first $j$ coordinates sum to $\ell$.
Carath\'eodory's theorem realizes the mean with at most $j+B-1$
atoms. Disjoint supports preserve the output bounds.

If $B>1$ then $\ell\ne i$, so $\ell\ge L$ and $B\le3$.
If $B=3$, then $i>2\lambda\ell\ge2\lambda z$ implies
$i>\lambda j$, hence $j\le n-2$. This leaves room for the
input plane except when $j=n$ and $B=2$. In that case put
all mass on the nontrivial choices. Then $\ell/j\ge\delta$
and $1/2\le1-\delta$. Transposition exchanges the local
orders and replaces $u_e$ by $-u_e$.
\end{proof}

\subsection{Proof of Theorem~\ref{transfer}}
For each slice let $G_\sigma$ be the graphs of $d$ independent
parameter copies. Require
\begin{equation}\label{gapbalance}
 \min_\sigma\dim(T\cap G_\sigma)\le(1-\delta)\dim T
 \quad\text{for every complex subspace }T.
\end{equation}
This condition is open by the incidence argument of
Lemma~\ref{planes}. Take the support of Lemma~\ref{balancegap},
repeating planes to obtain $d\ge n+1$ copies. Project $T$
injectively onto $\dim T$ coordinates. Counting these axes in
each plane and taking expectations gives \eqref{gapbalance}
at the limiting tuple, hence on a nonempty open set.

Impose \eqref{gapbalance} on every slice of $A$ and $A^{\mathsf T}$.
Also require rank $k$, possible by Lemmas~\ref{mixedminors} and
\ref{balancegap} since $\ell=k$ for the full slice, and distinct
values across copies at each entry, possible by varying $\tau$.
These open conditions intersect by irreducibility. The inverses
in \eqref{family} are regular on the parameter space. Specializing
as in Lemma~\ref{planes} gives a conjugate tuple over $K$ with
entries in $(0,1)$ at the given embedding. Each entry generates
$K$ by distinctness of its conjugates.

For rational $T$ the intersection dimensions in \eqref{gapbalance}
agree. Thus the graph and error dimensions $x,y$ of each slice
satisfy $ix\le\lambda jy$. Restrict inputs and project outputs
as in \eqref{ratio}. Formula~\eqref{BSform} bounds both exponents
by $\lambda$, and $W=E\oplus0$ gives equality in both orientations.
This proves \eqref{gapexps}. Corollary~\ref{rectangular} gives
\eqref{gapcost}.

\smallskip\noindent\emph{The digit rank.}
Fix $b$. For diagonal block $e$ of $D_\nu$ write $D_\nu^{(e)}$,
and put $B_\nu'=\sum_e\eta_e D_\nu^{(e)}$ over the $g_b$ labels. Off the diagonal, the equalities in \eqref{transoff}
survive \eqref{frameblock}, the common scaling in \eqref{family}
and digit extraction. Thus $B_\nu'$ is diagonal.

At $(x,x)$ the entries of $A$ are $b^{j_e}\alpha_x$, where
$\alpha_x=2\tau\xi_{b,x}\zeta_{b,x}(F_0)_{xx}$. Both extreme
shifts occur by \eqref{transdiag}, so $0<\alpha_x<b^{-2}$ and
$\alpha_x$ generates $K$. Its digits $d_{\nu,x}$ give
\begin{equation}\label{digitcycle}
 (B_\nu')_{xx}=b\,d_{\nu,x}-(b+1)d_{\nu+1,x}+d_{\nu+2,x}.
\end{equation}
The weights annihilate the numbers and act on their digits
by the shift polynomial $(Z-1)(Z-b)$.

Permuting rows and columns splits the Hankel matrix of $B_\nu'$
into $M_b$ scalar summands. Each is $H_{m,h+2}(\alpha_x;b)$
composed with multiplication by $(Z-1)(Z-b)$ on polynomials of
degree below $h$. The multiplication map has image of codimension
two, so each summand has rank at least $\min(m,h+2)-2-o(h+m)$
by \eqref{rectintro}. The weighted sum of $g_b$ submatrices
has rank at most $g_b\rank H_{m,h}(A;b)$. This proves
\eqref{gapdigits}. Taking $m=h=N$ gives \eqref{gapratio}.\qed

\subsection{A construction from two partitions}
We use the same weights here and in Section~\ref{framesec}.
For each $b$ take $g_b=2(b+1)$ labels with weights $+1$ on
$\mathcal E_+$ and $-1$ on $\mathcal E_-$, given by
\[
 \mathcal E_+=\{(i,i):0\le i\le b\},\qquad
 \mathcal E_-=\{(i,i+1):0\le i\le b\},
\]
where $i+1$ is read modulo $b+1$. Put
\begin{equation}\label{potentials}
 c_i=1-i(b-1)\quad(0\le i<b),\qquad c_b=b,\qquad d_j=j(b-1).
\end{equation}
We have $c_i+d_i=1$ for $i<b$, $c_b+d_b=b^2$ and $c_i+d_{i+1}=b$
for all $i$. Thus the shifts defined by $b^{j_e}=c_i+d_j$
satisfy the polynomial identity in \eqref{transdiag}. For
$P_1,P_2$ with unit diagonal and disjoint off-diagonal supports, set
\begin{equation}\label{blockmodel}
        K_e=(2c_i-\tfrac12)P_1+(2d_j-\tfrac12)P_2,
                        \qquad e=(i,j).
\end{equation}
The diagonal entries are $2b^{j_e}-1$. Each off-diagonal entry
depends on at most one index. Each index occurs once with each
sign, giving \eqref{transoff}.

\begin{corollary}[One or several prescribed bases]\label{strictgap}
Let $\mathcal B$ be a finite nonempty set of bases. Put
$g=\sum_{b\in\mathcal B}2(b+1)$, $M=\lfloor n/g\rfloor$ and
$a=\lceil\sqrt M\rceil$. If $d>n$ and
\begin{equation}\label{gaprange}
                 2a^{3/2}\le k<M/(2g),
\end{equation}
then the conclusions of Theorem~\ref{transfer} hold with
$M_b=M$ and $g_b=2(b+1)$ for every $b\in\mathcal B$.
\end{corollary}
\begin{proof}
Index the rows by $M$ distinct pairs in $[a]^2$. For the two
coordinate incidence matrices $R_i$ take $P_i=R_iR_i^{\mathsf T}$.
Distinct pairs agree in at most one coordinate. Thus
\eqref{blockmodel} applies with $X=[\,R_1\ \ R_2\,]$ and $C_e$
block diagonal, each block a nonzero scalar multiple of $I_a$.

Since $a^2\ge M>2gk\ge4ga^{3/2}$, we have $\sqrt a>4g$.
Thus $R_b=2a<k/2$ and $M\le k^2/16$. Any $t$ rows use at
least $t/a$ distinct first coordinates. Hence
\[
         t(2a-\rank X_{T,*})\le t(2a-t/a)\le a^3\le k^2/4
                          \qquad (t=|T|).
\]
Theorem~\ref{transfer} applies.
\end{proof}

For a fixed base $b$, taking $k=\lceil2a^{3/2}\rceil$ gives
$G_b(A)\gg_b n^{1/4}$ for every sufficiently large $n$.
For instance, if $n=gt^4$ and $k=2t^3$ with $t>4g$ an integer,
the factor is at least $t/(4g)$. In base two, $t=50$ gives
$n=37\,500\,000$, $k=250\,000$ and $G_2(A)\ge25/12$.

\subsection{Recurrence orders in a basis}
In every basis, some directions require orders well above the
lower endpoint of \eqref{band}.

\begin{corollary}\label{gapdirections}
For a matrix as in Theorem~\ref{transfer}, take equal lengths
$N$, fix $b\in\mathcal B$ and put $c=M_b/(2g_b n)$. For either linear or affine prediction and any
basis $v_1,\ldots,v_n$ of $\R^n$,
\[
 L_b^*(\mathrm{all})\ \ge\
 \frac1n\sum_{j=1}^n\min\{L_b^*(v_j),\lfloor N/2\rfloor\}
 \ \ge\ cN-o(N),
 \qquad c>k/n.
\]
For $0\le\theta<c$, at least
$n(c-\theta)/(1/2-\theta)-o(1)$ basis vectors require order
greater than $\theta N$. The estimates are uniform in the basis.
\end{corollary}
\begin{proof}
Put $w=\lfloor N/2\rfloor$ and $h_j=L_b^*(v_j)$. For $h_j<w$,
translate the recurrence polynomial with leading coefficient
$v_j$ to degrees $h_j,\ldots,w-1$. All these translates are
independent, as one sees from the leading coefficients in any
relation. Their images under $H_{w,w}$ are row constants,
a space of dimension at most $n$. Thus
\[
 \rank H_{w,w}\le nw-\sum_j(w-h_j)_++n
                =\sum_j\min(h_j,w)+n .
\]
Now use \eqref{gapdigits}. A common recurrence order works for
each $v_j$ by linearity, giving the first inequality. For the
count, bound each summand by $\theta N$ if $h_j\le\theta N$
and by $N/2$ otherwise.
\end{proof}

\section{Large gaps at prescribed size and rank}\label{framesec}

To improve the factor $n^{1/4}$ of Section~\ref{gapsection} to
$\sqrt n$ at $k=\lfloor\sqrt n\rfloor$, we need blocks of order
$k^2$. The matrices in \eqref{blockmodel} have disjoint
off-diagonal supports, but their common factor can lose too much
rank on large row sets. We construct a common factor with $q^2$
rows and $2q-1$ columns whose rank drops by at most $4q^2/t$
on any $t$ rows.

\subsection{The main estimate}
Recall the lower limit $G_b(A)$ in \eqref{gapratio}, with $A$
fixed. Write
\[
                 x=\min\{k,n/k\},\qquad g_b=2(b+1).
\]
\begin{theorem}[Prescribed size and rank]\label{framemain}
Let $n,k$ be positive integers, $K\subset\R$ a number field
of degree $d>n$, and $B$ an integer with
\begin{equation}\label{framerange}
               2\le B\le\min\{k/3072,(n/k)^{1/3}/5\}.
\end{equation}
There exists an $n$ by $n$ matrix $A\in\mathcal A_k(K)$ satisfying
\eqref{gapexps} and \eqref{gapcost}, each entry generating $K$,
such that in every integer base $2\le b\le B$,
\begin{align}
 \rank H_{m,h}(A;b)&\ge 2k\gamma_b\min(h,m)-o(h+m),
                                                  \label{framerect}\\
 G_b(A)&\ge\gamma_b,\label{framegap}\\
 \gamma_b&=\max\left\{2,
       \min\left\{\frac{k}{512g_b},\frac{\theta_b n}{4k g_b^2}\right\}
                      \right\},
 \quad
 \theta_b=\frac1{2B}+\frac1{2b(1+\log b)^2}.\label{framegamma}
\end{align}
In particular the same matrix gives
\begin{equation}\label{frameconsequence}
 G_b(A)\gg_b x,\qquad
 \min_{2\le b\le B}G_b(A)\gg
                 \min\left\{\frac{k}{B},\frac{n}{kB^3}\right\}.
\end{equation}
The second implied constant is absolute.
\end{theorem}

For each fixed $b$, the dimension bound $G_b(A)\le n/(2k)$
shows that the order $n/k$ is sharp for $k\ge\sqrt n$ and
$n/k$ sufficiently large. At $k=\lfloor\sqrt n\rfloor$ the
order is $\sqrt n$. Below this threshold the lower bound is
$\gg_b k$ however large $n$ is.

\subsection{A common factor with controlled rank}
We seek $P_-=P_+^{\mathsf T}$ with $P_+\circ P_-=I$, where
$\circ$ denotes entrywise multiplication. Hamed and Lee
\cite{HL} constructed such rational fooling-set matrices $P_+$
of order quadratic in their rank. For Theorem~\ref{transfer}
we also need control of a common factor on every set of rows.
We obtain it from the quaternary quadratic forms used by
Calderbank, Cameron, Kantor and Seidel \cite[Section 11]{CCKS}
to construct complex mutually unbiased bases.

\begin{lemma}\label{framemask}
Let $q=2^a$ with $a$ odd and positive, and $R=2q-1$.
There are an integer $q^2$ by $R$ matrix $X$ and a skew-symmetric
integer matrix $J$ of order $R$ with the following properties.
Put
\[
 G=q^{-1}XX^{\mathsf T},\qquad H=q^{-1}XJX^{\mathsf T},
 \qquad P_+=G+H,\quad P_-=G-H.
\]
Both $P_+$ and $P_-$ have unit diagonal and
$(P_+)_{uv}(P_-)_{uv}=0$ for $u\ne v$. For every nonempty set
$T$ of row indices,
\begin{equation}\label{framedefect}
            |T|\big(R-\rank X_{T,*}\big)\le 4q^2 .
\end{equation}
\end{lemma}
\begin{proof}
Write $F=\F_q$ and $\chi(t)=(-1)^{\operatorname{Tr}_{F/\F_2}(t)}$.
In a fixed binary basis of $F$, let $S_c$ represent the symmetric
form $\operatorname{Tr}_{F/\F_2}(cxy)$. Using $0,1$ representatives,
put $Q_c(x)=x^{\mathsf T}S_c x\bmod 4$. For $u=(c,d)\in F^2$ set
\[
 v_u(x)=\mathrm i^{Q_c(x)}\chi(dx),\qquad
 v_u(x)v_u(y)=v_u(x+y)\chi(cxy),\qquad
 \overline{v_u(x)}=v_u(x)\chi(cx^2).
\]
The identities follow by expanding $Q_c(x+y)$ modulo four.
Form $X_u$ from $v_u(0)=1$ and the pairs
$(\Re v_u(x),\Im v_u(x))$ for $x\ne0$. Let $J$ act by zero on
the first coordinate and by $\left(\begin{smallmatrix}0&-1\\1&0
\end{smallmatrix}\right)$ on each pair. Then
$q(G+\mathrm i H)_{uw}=\sum_x v_u(x)\overline{v_w(x)}$.

For $w=(c',d')$ with $c'=c$, orthogonality gives $q$ if $u=w$
and zero otherwise. For $c'\ne c$, expand the squared modulus
of the sum using pairs $(x+t,x)$. The inner sum is
$\sum_x\chi((c+c')tx)$ times a complex number of modulus one.
Only $t=0$ contributes, giving $q$. Thus the real and imaginary
parts are integers whose squares sum to $2^a$. As $a$ is odd,
dividing both integers repeatedly by two reduces the sum to two.
Their absolute values coincide, as required.

Apply the trace argument of the Welch bound \cite{Welch} to
$G_T=G_{T,T}$. Its diagonal entries are one, and the others
have absolute value at most $(2q)^{-1/2}$. For $t=|T|>0$,
Cauchy--Schwarz on its nonzero eigenvalues gives
\begin{equation}\label{welchframe}
 \rank X_{T,*}=\rank G_T
 \ \ge\ \frac{(\operatorname{tr}G_T)^2}{\operatorname{tr}(G_T^2)}
 \ \ge\ \frac{2qt}{2q+t-1}.
\end{equation}
Hence
$t(R-\rank X_{T,*})\le 2q(2q-1)t/(2q+t-1)<4q^2$.
\end{proof}

\subsection{Choosing the block sizes}
We first allow a separate target for each base.

\begin{proposition}\label{framefinite}
For a finite nonempty set $\mathcal B$ of integer bases choose
positive integers $M_b$ and an odd power $q$ of two such that
\begin{equation}\label{frameconditions}
  4q\le k,\qquad 2g_b k<M_b\le q^2\quad(b\in\mathcal B),
  \qquad \sum_{b\in\mathcal B}g_b M_b\le n .
\end{equation}
For every $K\subset\R$ of degree $d>n$ there is an $n$ by $n$
matrix $A\in\mathcal A_k(K)$ satisfying \eqref{gapexps} and
\eqref{gapcost}, with each entry generating $K$, such that
\begin{equation}\label{framefinitebound}
 \rank H_{m,h}(A;b)\ge (M_b/g_b)\min(h,m)-o(h+m)
                 \qquad(b\in\mathcal B).
\end{equation}
In particular $G_b(A)\ge M_b/(2g_b k)>1$.
\end{proposition}
\begin{proof}
Restrict $X$ in Lemma~\ref{framemask} to $M_b$ rows. Then
$R_b=2q-1<k/2$ and $4q^2\le k^2/4$, as in \eqref{transferdef}.
In \eqref{blockmodel} take the corresponding restrictions of
$P_+,P_-$, so for $e=(i,j)$,
\[
 C_e=q^{-1}\big((2(c_i+d_j)-1)I_{R_b}+2(c_i-d_j)J\big).
\]
This matrix is invertible since $c_i+d_j\in\{1,b,b^2\}$ and
$J$ is real skew-symmetric. The cycle in \eqref{potentials}
gives \eqref{transdiag} and \eqref{transoff}. Now apply
Theorem~\ref{transfer}.
\end{proof}

\begin{proof}[Proof of Theorem~\ref{framemain}]
Take the largest odd power $q$ of two with $4q\le k$, so
$q>k/16$. For $2\le b\le B$ take
\begin{equation}\label{frameallocated}
             M_b=\min\{q^2,\lfloor\theta_b n/g_b\rfloor\}.
\end{equation}
Integral comparison gives $\sum_b\theta_b\le1$. As $g_b\le3B$,
$k\ge3072B$ and $n/k\ge125B^3$, both terms in the minimum are
at least $4g_b k$. Proposition~\ref{framefinite} gives
\eqref{framegamma} on allowing a factor of two for the floor.
The two summands of $\theta_b$ give \eqref{frameconsequence}.
\end{proof}

\smallskip\noindent\emph{Finite examples.}
For $q=128$, $k=512$ and $M_2=12\,288$, we obtain $G_2(A)\ge2$
whenever $n\ge73\,728$. For $q=512$, $k=2048$ and $M_b=4g_b k$
for $2\le b\le10$, we obtain $G_b(A)\ge2$ in all nine bases
whenever $n\ge16\,416\,768$. Both examples require $d>n$.

\subsection{What a weighted sum of blocks can prove}
Let $B_e$ be a list of $g$ square submatrices of order $M$ of
a rank $k$ matrix $A$. Suppose $(B_e)_{xx}=b^{j_e}\alpha_x$,
where $j_e\in\Z_{\ge0}$ and the $\alpha_x$ are algebraic
irrationals. Give the blocks nonzero real weights $\eta_e$ such that
\begin{equation}\label{framecancel}
 P(Z)=\sum_e\eta_e Z^{j_e}\ne0,\qquad
 \sum_{e:(B_e)_{xy}=v}\eta_e=0
       \quad(x\ne y,\ v\in\R).
\end{equation}
For entries in $(0,1)$, the argument after \eqref{digitcycle}
gives $G_b(A)\ge c=M/(2gk)$, since multiplication by $P$ costs
at most $\deg P$ per index. We call $c$ the \emph{guarantee}
of the list. The upper bounds below concern $c$ alone.

\begin{proposition}\label{framegeneralupper}
Suppose $\omega^\times(A^{\mathsf T})=(n-k)/k$, with $k<n$.
If $\im B_e\subseteq\im A_{I,*}$ for every $e$ and one fixed
ordered set $I$ of $M$ rows of $A$, then
\begin{equation}\label{frameglobalcap}
 M\le 1+(g-1)\frac{nk(k-1)}{n+k(k-1)} .
\end{equation}
If the row sets are also disjoint, then
$c\le\min\{k/2,n/(2g^2k)\}$. Both assertions hold with rows
and columns interchanged and the exponent hypothesis on $A$.
\end{proposition}
\begin{proof}
Write $A=WZ$ with inner dimension $k$. Any $j$ rows of $W$
and the corresponding rows of $A$ have the same rank $\rho$,
positive since rank zero gives an exact error. For these $j$
inputs of $A^{\mathsf T}$ and all outputs, the pencil bound
\cite[Proposition 6]{BS} on the pure input space gives
\[
 \frac{n(j-\rho)}{j\rho}\le\frac{n-k}k,\qquad
 k-\rho\le k\rho(1/j-1/n).
\]
In particular, at most $nk(k-1)/(n+k(k-1))$ rows of $W$
can lie in any proper hyperplane.

Fix a column index $y$ and combine identical columns $(B_e)_{*,y}$
by adding weights. After discarding zero totals, some column
remains since its $y$th entry determines the shift and $P\ne0$.
Fix one such column. At each $x\ne y$ another remaining column
agrees with it by \eqref{framecancel}. Each difference is
nonzero and lies in $\im W_{I,*}$, so its zeros correspond to
rows in a proper hyperplane. At most $g-1$ hyperplanes thus
cover $M-1$ positions. This proves \eqref{frameglobalcap} and
in particular $M\le gk^2$. Disjointness gives $gM\le n$.
Transpose for the remaining assertions.
\end{proof}

The common space condition holds in \eqref{frameblock} since
the row multipliers are shared and $S_e$ is invertible. A fixed
invertible diagonal scaling of the space also preserves zero
positions. Thus for disjoint row sets and a common space the
order $x$ in \eqref{frameconsequence} is sharp at each fixed
base, even if the partition of the labels varies with position.

\begin{proposition}\label{frametwoupper}
Suppose the off-diagonal positions split into two sets, each
with a fixed partition of the labels into classes of total
weight zero. At each position in that set the entries agree
within each class. Under \eqref{framecancel}, if $M>gk$ then
\begin{equation}\label{framegmin}
                     g\ge 2(b+1),\qquad M\le4k^2 .
\end{equation}
No common factor or exponent condition is required.
\end{proposition}
\begin{proof}
Form a bipartite multigraph with the classes of the two
partitions as vertices and the labels as edges, oriented from
left to right. The weights form a circulation. A spanning
forest decomposes it into alternating unit circulations on
simple cycles with real coefficients. On some cycle the
alternating sum $Q(Z)$ of the $Z^{j_e}$ is nonzero. Its signed
matrix sum is $Q(b)\operatorname{diag}(\alpha_x)$ of rank at
most $gk<M$. Thus $Q(b)=Q(1)=0$, the second equality by
alternation.

Divide out the lowest power of $Z$. The nonzero constant
coefficient is divisible by $b$, so the positive and negative
coefficients each have total absolute value at least $b$.
Equality would concentrate one sign at degree zero and the
other at positive degrees, contradicting $Q(b)=0$. Each total
is at least $b+1$, so the cycle has at least $2(b+1)$ edges.

In each partition some class contains two distinct shifts,
since $P\ne0$. Subtract the corresponding matrices in each
case. The entrywise product of the two differences is invertible
diagonal. Each difference has rank at most $2k$, so expanding
both into rank one terms gives $M\le4k^2$.
\end{proof}

\subsection{The exact size for two partitions}
Assume all blocks have disjoint row sets and disjoint column
sets, even across bases, and allow any two partitions as in
Proposition~\ref{frametwoupper}. For each target $T_b>1$ we
require $M_b/(2gk)\ge T_b$, where $g$ is the number of blocks
at $b$ and $g_b=2(b+1)$ its minimum.

\begin{corollary}\label{framecost}
Put $m_b=\lceil 2g_b kT_b\rceil$ and let $q$ be the largest odd
power of two with $4q\le k$, assuming $k\ge8$. The requirement
forces
\begin{equation}\label{framecosteq}
      n\ge\sum_{b\in\mathcal B}g_bm_b,\qquad
      m_b\le4k^2\quad(b\in\mathcal B).
\end{equation}
If $\max_b m_b\le q^2$, the lower bound on $n$ is exact for
this method for every $d>n$, with both exponents optimal and
each entry generating $K$.
\end{corollary}
\begin{proof}
Sum the costs using $g\ge g_b$ and $4k^2\ge M_b\ge m_b$ from
Proposition~\ref{frametwoupper}. Conversely, take $M_b=m_b$
in Proposition~\ref{framefinite}. The two partitions are by
the two components of the cycle labels.
\end{proof}

For a common target $T>1$ and all bases through $B$, the cost is
\begin{equation}\label{frametarget}
 \sum_{b=2}^B g_b\lceil 2g_b kT\rceil
       =\frac83 kTB^3+O(kTB^2).
\end{equation}
Consequently the largest endpoint for this guarantee satisfies
\begin{equation}\label{frameendpoint}
 B_{\max}\sim\left(\frac{3n}{8kT}\right)^{1/3}
 \quad\text{if}\quad
 Y=(n/(kT))^{1/3}\to\infty,\qquad TY=o(k).
\end{equation}
Indeed \eqref{framecosteq} forces $B=O(Y)$. In this range
$\max_b m_b=o(k^2)$, so the criterion is exact.
For $n=k^2$ and $T=k^{1-\eps}$ with fixed $0<\eps<1$, we obtain
\[
               B_{\max}\sim(3/8)^{1/3}k^{\eps/3}.
\]
Thus for $0<c<(3/8)^{1/3}$ and all large $k$, one matrix gives
$G_b(A)\ge k^{1-\eps}$ through $\lfloor ck^{\eps/3}\rfloor$.
For a strict guarantee above one, the largest endpoint has
order $\min\{k,(n/k)^{1/3}\}$ as $x\to\infty$, by
\eqref{framegmin}, \eqref{framecosteq} and Theorem~\ref{framemain}.

\smallskip\noindent\emph{Simultaneous rates at fixed bases.}
Let $n=k^2$ and prescribe $a_b>0$ for $b\ge2$. With disjoint
blocks and two partitions, a sequence of matrices can guarantee
$ck a_b$ for some $c>0$ and every fixed $b$ once $k$ is large
enough in terms of $b$ if and only if
\begin{equation}\label{framesummable}
                      \sum_{b\ge2} b^2 a_b<\infty .
\end{equation}
For necessity apply \eqref{framecosteq} on each initial interval
and let its endpoint grow. Conversely choose $c>0$ with
$4c\sum_b g_b^2 a_b<1$ and $4c\sup_b g_b a_b<1/256$.
On the finite set where $T_b=ck a_b\ge2$, we have
$m_b\le4ck^2g_b a_b<q^2$ and total cost at most $k^2$.
Apply Corollary~\ref{framecost}. For example,
$a_b=b^{-3}(1+\log b)^{-1-\eta}$ works for every $\eta>0$,
whereas $a_b=b^{-3}$ fails.

\subsection{More than two partitions}
Allowing the partition to vary with the off-diagonal position
reduces the minimum number of blocks from $2(b+1)$ to
$(2+o(1))\log b/\log\log b$. We first bound the minors of the
incidence matrix, then construct weights and rational matrices
attaining the asymptotic bound.

\begin{lemma}\label{arbitraryprice}
For any list satisfying \eqref{framecancel} with $M>gk$,
\begin{equation}\label{labeldet}
        b\le g\,g^{(g-1)/2}.
\end{equation}
If only $t$ different partitions are required, each having weight
sum zero on every class and constant entries within each class on
the corresponding positions, the right side can be replaced by
$g\,t^{(g-1)/2}$. More generally for any integer $h\ge1$,
\[
 M>g\binom{k+h-1}{h}
 \quad\Longrightarrow\quad
 P(1)=P(b)=\cdots=P(b^h)=0,\qquad
 b^{h(h+1)/2}\le2g(g/4)^{g/2}.
\]
The bound with $t$ also holds with $b^{h(h+1)/2}$ on the left
under this stronger size hypothesis.
\end{lemma}
\begin{proof}
Let the incidence matrix have one row for each class of each
partition. Its kernel contains the weights. For any kernel
vector $w$ put $Q(Z)=\sum_e w_e Z^{j_e}$. Then $Q(1)=0$.
For $1\le a\le h$, the sum of the entrywise $a$th powers of
the $B_e$ with weights $w_e$ is $Q(b^a)\operatorname{diag}(\alpha_x^a)$.
Its rank is at most $g\binom{k+a-1}{a}$ by the symmetric power
bound \cite[Lemma 2.3]{Alon}. The size hypothesis forces
$Q(b^a)=0$, in particular for $Q=P$.

Choose $r$ independent rows and a column basis, where $r<g$
is the rank. Expressing the other columns in this basis by
Cramer's rule gives integral kernel generators supported on at
most $r+1$ columns, with entries equal to signed minors of
order $r$. Some generator has $Q\ne0$. After removing its
lowest power of $Z$, we have $\prod_{a=0}^h(Z-b^a)\mid Q$
in $\Z[Z]$. Thus the first nonzero coefficient is divisible by
$b^{h(h+1)/2}$.

This coefficient sums at most $g$ minors. Hadamard's inequality
bounds each by $g^{r/2}$ in absolute value, or by $t^{r/2}$
for columns with at most $t$ ones. Taking $h=1$ gives
\eqref{labeldet}. Replacing the entries $x$ by $1-2x$ and
bordering by ones gives the sharper bound
\[
 g\,\frac{(r+1)^{(r+1)/2}}{2^r}\le2g(g/4)^{g/2}.\qedhere
\]
\end{proof}

In particular, if at most three distinct shifts are used, then
\[
               \frac{M}{2gk}\le\frac{k+1}{4}.
\]
Otherwise $P(1)=P(b)=P(b^2)=0$ by the lemma with $h=2$,
contradicting the Vandermonde determinant on the distinct
$b^{j_e}$. This requires no common factor, exponent condition
or disjointness. For $k=1$ the guarantee is at most $1/2$,
since $M>g$ would give infinitely many roots of $P$.

\subsection{Weights for many partitions}\label{binaryweights}
We reverse the incidence argument. A zero-one system with a
one-dimensional kernel will supply the weights if a normalized
kernel vector has sum zero and two coordinates $1,b$.
We use Hadamard matrices for an explicit construction and compare
it below with \cite[Theorem 5.2]{Prajapati}.

\begin{lemma}[A binary system with a prescribed coordinate]\label{binarysystem}
For all sufficiently large $m$ there is an integer $P_m$ with
\begin{equation}\label{binaryinterval}
          \log P_m=\frac m2\log(m/8)+o(m)
\end{equation}
such that for each integer $0\le b<P_m$ there is an $(m-1)$
by $m$ zero-one matrix $E$ whose minor omitting the first column
is $\pm1$. The solution of $Ew=0$ with first coordinate one has
sum zero and a second prescribed coordinate equal to $b$.
As $b$ varies, all but $\tfrac12\log_2 m+O(1)$ columns can
be held fixed. The number of varying columns is optimal up to
an additive constant. In particular, every integer $0\le b<P_m$ is the
determinant of a zero-one matrix of order $m$ with a prescribed
minor of absolute value one.
\end{lemma}

\begin{proof}
\emph{Radices.} Choose normalized Hadamard matrices of orders
$s_1,\ldots,s_t\ge8$ divisible by four. For each order $s$ use
the radix $u=s/4$ for $s-2$ consecutive steps. Write
\[
 S=\sum_i s_i,\qquad D=S-2t,\qquad
 P=\prod_i (s_i/4)^{s_i-2},\qquad
 h=\lceil\log_2(\max_i s_i/4)\rceil .
\]
For $0\le b<P$, successive divisions in reverse order give
digits $0\le d_j<u_j$ with $x_0=0$, $x_j=u_jx_{j-1}+d_j$
and $x_D=b$. We encode this recursion by subset sums equal to zero.

\smallskip\noindent\emph{Digit variables.}
For a free variable $a$ form $z_\nu=-2^\nu a$, $0\le\nu<h$.
Start with $z_0+a=0$. Each doubling uses two new variables
$r,r'$ and the equations
\[
         r+z_\nu=0,\qquad r'+z_\nu=0,\qquad
                        z_{\nu+1}+r+r'=0 .
\]
This takes $3h-2$ variables besides $a$. A subset of the $z_\nu$
now sums to $-d a$ for each possible digit $d$.

\smallskip\noindent\emph{One Hadamard block.}
Delete the first row and column of a normalized Hadamard
matrix of order $s$ and replace each remaining entry $x$ by
$(1-x)/2$. The columns have weight $s/2$ and pairwise
intersection size $s/4=u$. Write the result as $[\,W\ \ w_*\,]$.
Then
\begin{equation}\label{corebinary}
              W^{\mathsf T}W=u(I+\mathbf1\mathbf1^{\mathsf T}),
              \qquad w_*^{\mathsf T}W=u\mathbf1^{\mathsf T}.
\end{equation}
Let $X$ list the $s-2$ inputs $x_{j-1}$ of the block.
Introduce $s-1$ variables $y$ and a scalar $\sigma$ satisfying
\[
                y+WX=0,\qquad \sigma+w_*^{\mathsf T}y=0.
\]
For a step $j$ in position $i$ of this block impose
\begin{equation}\label{binaryupdate}
       x_j+(W^{\mathsf T}y)_i
                  +\sigma+\sum_{\nu:\ \text{bit }\nu\text{ of }d_j=1} z_\nu=0 .
\end{equation}
By \eqref{corebinary}, $W^{\mathsf T}y+\sigma\mathbf1=-uX$.
Elimination gives $x_j=u_jx_{j-1}+d_j a$. No equation uses a
variable twice. Set $x_0=0$ and add one variable solely to make the coordinate
sum zero.

\smallskip\noindent\emph{The unit minor.}
There are $m_0=2S-2t+3h+1$ variables and $m_0-1$ equations.
Delete the column of $a$. Eliminate $y,\sigma$ in each block,
then the doubling variables, the $x_j$ in order and the last
variable. All pivots are one, so the minor is $\pm1$.
Since $x_D=ba$, appending the row extracting $x_D$ gives
absolute determinant $b$ by cofactor expansion. The pivot
order is independent of $b$, so a fixed row order gives
determinant $b$ throughout. Only the $z_\nu$ columns in
\eqref{binaryupdate} vary. Pad to order $m$ with variables
constrained to zero.

\smallskip\noindent\emph{Choice of orders.}
Tensor products give normalized Hadamard matrices of orders
$2^\alpha12^\beta$. For order twelve, border a core by ones
and take its positive positions to be the translates of
$\{1,3,4,5,9\}$ modulo eleven. Counting differences gives
two common points for each pair of distinct translates.

For all large $S$ there is such an order $s\le S$ divisible by
eight with $s=(1-o(1))S$. Indeed, by irrationality of $\log_2 12$,
a finite initial segment of its multiples is arbitrarily dense
modulo one. Choose $\beta$ from this segment just below
$\log_2 S$ modulo one, then take the largest $\alpha$ with
$2^\alpha12^\beta\le S$. For large $S$ we have $\alpha\ge3$.

Take $S$ to be the largest multiple of eight at most
$m/2-4\log_2 m$. Use $s$ and the distinct powers of two in
the binary expansion of $r=S-s$. Then $t,h=O(\log m)$ and
$m_0\le m$. For $r>0$ the geometric series gives
$\sum_{i>1}s_i\log(r/s_i)=O(r)$, with $s_1=s$. Since
$r\log(S/r)=o(S)$, we have $\sum_i s_i\log s_i=S\log S-o(S)$.
Consequently
\[
 \log P=\sum_i(s_i-2)\log(s_i/4)
        =S\log(S/4)+o(S)=\tfrac m2\log(m/8)+o(m).
\]
Denote this interval length $P$ by $\widehat P_m$.

\smallskip\noindent\emph{Varying columns.}
So far $h\le\log_2 m+O(1)$ columns vary. We halve the leading
constant by discrepancy rounding, building on the short integer
rows of \cite[Lemma 5.1]{Prajapati} and the binary encoding
of \cite[Corollary 8]{Shitov}.

Let $B$ be an $(r-1)$ by $r$ zero-one matrix whose minor
omitting column $i$ is $\pm1$. Let $c$ span its kernel, with
$c_i=1$ and $c_j=M>0$. For each integer $0\le b\le M$ there
is an $a\in\Z^r$ with
\[
               c^{\mathsf T}a=-b,\qquad \|a\|_\infty\ll\sqrt r .
\]
Indeed $-be_i=-(b/M)e_j+B^{\mathsf T}u$ for some real $u$,
since the difference is perpendicular to $c$. By Spencer's
discrepancy theorem \cite{Spencer} and the linear discrepancy
bound of Lov\'asz, Spencer and Vesztergombi \cite{LSV}, there is
an integral $v$ with $\|B^{\mathsf T}(u-v)\|_\infty\ll\sqrt r$.
Here we subtract integer parts and pad each column restriction
of $B^{\mathsf T}$ with zeros to order $r$. Take $a=-be_i-B^{\mathsf T}v$.

Now consider
\[
                    B^{\mathsf T}y+e_i x+a t=0 .
\]
Deleting the column of $t$ leaves a unimodular matrix, and
multiplication by $c^{\mathsf T}$ gives $x=bt$. Choose
$H=\tfrac12\log_2 r+O(1)$ with $2^{H-1}>\|a\|_\infty$ for
every $b$. Form $z_\nu=-2^\nu t$ for $0\le\nu<H$ as above,
and one more variable $-z_{H-1}$. Adding to it the $z_\nu$
selected by the bits of $2^{H-1}-a_l$ gives $a_l t$.
Only the $H$ columns of the $z_\nu$ vary. Append a variable to
make the coordinate sum zero and put $t$ first. The auxiliary
equations have unit pivots, so the order is $r+3H+1$ and the
minor is still $\pm1$ with sign independent of $b$.

Take $r=m-\lceil C\log m\rceil$ for a sufficiently large $C$
and use $M=\widehat P_r-1$ from the first construction. Pad to
order $m$ with variables constrained to zero. Then
$P_m=\widehat P_r$ satisfies \eqref{binaryinterval} since
$m-r=O(\log m)$. Conversely, varying $u$ columns gives at most
$2^{(m-1)u}$ systems. The prescribed coordinate determines $b$,
so $u\ge(\log_2 P_m)/(m-1)=\tfrac12\log_2 m-O(1)$.
\end{proof}

For example, one block of order eight gives $D=6$, $h=1$ and
$m_0=18$. Varying six entries of one column gives determinants
$0$ through $63$. For $b=45$ the digits in \eqref{binaryupdate}
are $1,0,1,1,0,1$.

\smallskip\noindent\emph{From a binary system to partitions.}
For $b\ge2$ put
\[
          \ell(b)=\frac{\log(2b)}{\log\log(4b)} .
\]
This function is positive and increasing for $b\ge2$, with
$\ell(b)\sim\log b/\log\log b$. For each partition $\nu$ we
seek rationals $a_{\nu e}$, constant on each class, such that
\begin{equation}\label{labelspan}
 \sum_\nu a_{\nu e}=b^{j_e},\qquad
 \sum_e\eta_e Z^{j_e}=(Z-1)(Z-b).
\end{equation}
On every class we require the weights to sum to zero.

\begin{corollary}\label{labelsharp}
There are lists as in \eqref{labelspan} with $j_e\in\{0,1,2\}$,
$O(\ell(b))$ partitions, and
\begin{equation}\label{arbitrarycount}
               g=(2+o(1))\ell(b)\qquad(b\to\infty).
\end{equation}
With three partitions one can take $g=O(\log(2b))$.
Both orders of magnitude and the leading constant in
\eqref{arbitrarycount} are optimal for these lists. The same
lower bounds hold under \eqref{framecancel} when $M>gk$.
\end{corollary}
\begin{proof}
Choose $m=(2+o(1))\ell(b)$ with $P_m>b$ in
Lemma~\ref{binarysystem}. Indeed \eqref{binaryinterval} suffices
with $m=\lceil(2+\epsilon)\ell(b)\rceil$ for each fixed
$\epsilon>0$. Use the normalized kernel vector as weights.
Give the coordinates $b,1$ shifts zero and two, respectively,
and all others shift one. The weights sum to zero, giving the
polynomial in \eqref{labelspan}.

Partition the labels by each row support and its complement,
omitting empty classes. Since $(b^{j_e})_e$ is orthogonal to
the kernel, it is a rational combination of the rows, giving
the $a_{\nu e}$. Discard zero weights. To keep $m$ labels or ensure
$g\ge6$, split a nonzero weight equally among copies of its label.

For three partitions, let $1,d_1,\ldots,d_h$ be the binary
digits of $b$. Use the equations
\[
             x_i=x_{i-1}+x_{i-1}+d_i x_0
                         \qquad(1\le i\le h).
\]
Count repeated summands separately and omit $d_i x_0$ when
$d_i=0$. Give each occurrence two labels of opposite weights.
The first partition pairs the two labels. For each variable
the second pairs the negative label of each occurrence with
the positive label of the next, cyclically. The third uses
two classes per equation, one with the indicated signs after
moving all terms to the left and one with opposite signs.

The first two partitions leave one value per variable and the
third imposes exactly the displayed equations. Thus the kernel
is one-dimensional. Normalize by $x_0=1$, giving $x_h=b$.
Assign shifts as above to positive copies of $x_h,x_0$ and
shift one to the rest. The row space argument gives
\eqref{labelspan} with $2\sum_{i=1}^h(3+d_i)\le8\log_2 b$
labels. The lower bounds follow from Lemma~\ref{arbitraryprice}.
For \eqref{labelspan} alone its proof still applies, since the
incidence kernel is orthogonal to $(b^{j_e})_e$.
\end{proof}

\smallskip\noindent\emph{A sharper count.}
To apply Prajapati's theorem \cite[Theorem 5.2]{Prajapati},
define $R(t)\ge4$ for $t\ge1$ by
\begin{equation}\label{radius}
              F(R(t))=\log t,\qquad
              F(u)=\tfrac12 u\log(u/4).
\end{equation}
For each positive integer $b$ the theorem gives a zero-one
matrix $D$ of order at most $R(b)+O(R(b)^{0.525})$ with
$|\det D|=b$ and $(D^{-1}\mathbf 1)_i=1/b$ for some $i$.
We do not use its nonnegativity assertion.

Let $\Delta_m$ be the first positive integer missing among the
determinants of zero-one matrices of order $m$. Shah \cite{Shah}
proved $\Delta_m\gg2^m/m$, and Shitov \cite[Theorem 1]{Shitov}
proved $\log\Delta_m\ge\tfrac m2\log m-7m\log\log m$ for large $m$.
For comparison with \eqref{binaryinterval}, we have
\[
 \log\Delta_m=F(m)+O(m^{0.525}\log m),\qquad
 \Delta_m/P_m=2^{m/2+o(m)}.
\]
Indeed, for every $b$ with $\log b\le F(m-Cm^{0.525})$ and a
sufficiently large absolute $C$, the matrix above has order at
most $m$. Pad by an identity matrix and interchange rows if needed.
Conversely, the bordered Hadamard bound gives
$\log\Delta_m\le F(m)+O(\log m)$. The ratio follows from
\eqref{binaryinterval}.

To obtain a homogeneous system, adjoin three variables $u,v,w$
and impose
\begin{equation}\label{denominatorlift}
 Dx+u\mathbf1=0,\qquad u+v=0,\qquad
                  \mathbf1^{\mathsf T}x+u+v+w=0 .
\end{equation}
The kernel is spanned by $x=bD^{-1}\mathbf1$, $u=-b$, $v=b$,
$w=-\mathbf1^{\mathsf T}x$. Thus $x_i=1$ and the coordinates
sum to zero. Since $v,w$ supply unit pivots, deleting the
column of $x_i$ gives a minor of absolute value
$|\det D|(D^{-1}\mathbf1)_i=1$ by Cramer's rule. Give $x_i,v$
shifts two and zero as in Corollary~\ref{labelsharp}. Discard
zero weights and split a nonzero weight if necessary.

Take $M=\lfloor\exp F(m-Cm^{0.525})\rfloor$ with $C$ large
enough that \eqref{denominatorlift} for $b=M$ uses at most
$m-m^{0.525}$ variables. Apply the rounding argument of
Lemma~\ref{binarysystem} to this one system and pad with
variables constrained to zero. Only $\tfrac12\log_2 m+O(1)$
columns vary for $0\le b\le M$. The logarithm of the interval
length is $F(m)+O(m^{0.525}\log m)$, since $F'(m)=O(\log m)$.

For the label count, the lower bound and the construction
with $O(\ell(b))$ partitions give, respectively,
\begin{equation}\label{labelradius}
       g\ge R(b)-O(1),\qquad
       g_{\rm constr}=R(b)+O(R(b)^{0.525}).
\end{equation}
Indeed Lemma~\ref{arbitraryprice} gives
$\log b\le F(g)+O(\log g)$, and $F'(u)\asymp\log u$ for large
$u$. The construction uses \eqref{denominatorlift}. In contrast,
for the least sufficiently large $m$ with $P_m>b$, applying
\eqref{binaryinterval} at $m$ and $m-1$ gives
$2\log b/m=\log(m/8)+o(1)$.

\subsection{Realizing the partitions by rational matrices}
We need one matrix with unit diagonal per partition, with
pairwise disjoint off-diagonal supports. We apply rational
linear functionals to the phases in the odd characteristic
construction of mutually unbiased bases of Wootters and Fields
\cite{WF}, in the form of \cite[Theorem 2]{KR}.

\begin{lemma}\label{primemask}
Let $p$ be an odd prime and $q=p^a$ with $a$ odd and positive.
Put $R=1+(p-1)(q-1)$. There is a rational $q^2$ by $R$ matrix
$X$ with
\begin{equation}\label{primedef}
             |T|(R-\rank X_{T,*})\le 2(p-1)^2q^2
\end{equation}
for every set of rows. There are $(p-1)/2$ rational matrices
$C_\nu$ of order $R$ such that
$P_\nu=XC_\nu X^{\mathsf T}$ have unit diagonal and pairwise
disjoint supports off the diagonal. Moreover $\sum_\nu r_\nu C_\nu$
is invertible for all rational $r_\nu$ with $\sum_\nu r_\nu\ne0$.
\end{lemma}
\begin{proof}
Write $F=\F_q$, $\zeta=\exp(2\pi\mathrm i/p)$, $E=\Q(\zeta)$
and $\psi(x)=\zeta^{\operatorname{Tr}_{F/\F_p}(x)}$.
For $u=(c,d)\in F^2$ use $v_u(x)=\psi(cx^2+dx)$ and
\[
 S_{uw}=\sum_{x\in F} v_u(x)\overline{v_w(x)},\qquad
                  G_0=\sum_{x\in F}\psi(x^2).
\]
On the diagonal $S_{uu}=q$. Off the diagonal the sum vanishes
by orthogonality if the quadratic terms cancel. Otherwise it
equals $\pm G_0\zeta^j$ for some $j\in\F_p$, by completing
the square and using $\sum_x\psi(cx^2)=\chi_F(c)G_0$ for
$c\ne0$. Here $\chi_F$ is the quadratic character and the
identity follows by counting square roots. The substitution
$(x,y)\mapsto(x-y,x+y)$ gives $|G_0|^2=q$.

Let $\chi$ be the quadratic character on $\F_p$, with
$\chi(0)=0$. Since $a$ is odd, $\zeta\mapsto\zeta^t$ multiplies
both $G_0^{-1}$ and the nonzero sum $\sum_j\chi(j)\zeta^j$
by $\chi(t)$. Hence
\[
           G_0^{-1}=c_0\sum_j\chi(j)\zeta^j,\qquad
                       c_0\in\Q^\times.
\]
Pair each nonzero square $u_\nu$ of $\F_p$ with a distinct
nonsquare $w_\nu$. There is a rational linear functional
$f_\nu:E\to\Q$ with
\[
        f_\nu(G_0\zeta^j)=
            \frac{\ind_{j=u_\nu}-\ind_{j=w_\nu}}{2c_0}.
\]
Indeed the only relation up to scale is that the $p$ arguments
sum to zero. Thus $f_\nu(1)=1$ and
$P_\nu=(q^{-1}f_\nu(S_{uw}))_{u,w}$ have the required supports.

Form $X_u$ from $v_u(0)=1$ and the coordinates of each
$v_u(x)$, $x\ne0$, in a fixed rational basis of $E$. For a
functional $f$ let $C(f)$ be block diagonal with first entry
$f(1)/q$ and remaining blocks representing
$(r,s)\mapsto f(r\bar s)/q$. This pairing is nondegenerate for
$f\ne0$ since $E$ is a field. Thus $C_\nu=C(f_\nu)$ gives the
factorization and the asserted invertibility.

Over $\CC$ pass from each group of $p-1$ coordinates to the
embeddings of $E$. The columns are distinct characters of $F^2$
with frequencies
\[
             (r x^2, r x),\qquad r\in\F_p^\times,\ x\ne0,
\]
and zero, represented by $x=0$, $r=1$. Each nonzero difference
occurs at most $2(p-1)^2$ times. Indeed, fix $r,s\ne0$ and
prescribe $rx-sy$ and $rx^2-sy^2$. Eliminating $y$ gives a
quadratic for $r\ne s$. For $r=s$ the first difference must
be nonzero, leaving a linear equation.

Write $Y$ for the transformed matrix and $\Pi$ for the
orthogonal projection onto $\ker Y_{T,*}$, of rank $\rho$.
Since $|Y_{u\alpha}|=1$, the diagonal terms in $Y_u\Pi Y_u^*$
sum to $\rho$. For $u\in T$ the expression vanishes. Averaging
over $F^2$, character orthogonality and Cauchy--Schwarz on
each group of equal differences give
\[
 \frac{|T|}{q^2}\rho^2
 \le\mathbb E_u|Y_u\Pi Y_u^*-\rho|^2
 \le 2(p-1)^2\sum_{\alpha\ne\beta}|\Pi_{\alpha\beta}|^2
 \le 2(p-1)^2\rho .
\]
Since the column change is invertible, this is \eqref{primedef}.
\end{proof}

\begin{proposition}\label{manytransfer}
For each $b$ in a finite nonempty set $\mathcal B$ take a list
as in \eqref{labelspan} with $g'_b\ge6$ labels, $t_b$ partitions
and shifts in $\{0,1,2\}$. Choose an odd prime $p_b\ge 2t_b+1$
and a positive odd power $q_b$ of $p_b$. If
\begin{equation}\label{manyfinite}
 4p_b q_b\le k,\qquad
 2g'_b k<M_b\le q_b^2,\qquad \sum_b g'_b M_b\le n ,
\end{equation}
then for $d>n$ the conclusions of Theorem~\ref{transfer}
hold with the block counts $g'_b$.
\end{proposition}
\begin{proof}
In Lemma~\ref{primemask} take $p=p_b$, $q=q_b$ and retain $M_b$
rows of $X$. Then $R_b=1+(p-1)(q-1)<pq\le k/4$ and
$2(p-1)^2q^2\le k^2/4$, giving \eqref{transferdef}. Set
\[
             C_e=\sum_{\nu=1}^{t_b}
                         (2a_{\nu e}-1/t_b)C_\nu .
\]
The coefficients sum to $2b^{j_e}-1$, so $C_e$ is invertible.
We get \eqref{transdiag} from \eqref{labelspan} and
\eqref{transoff} since each off-diagonal position uses at most
one partition. Now $q^2\le k^2/16$, so Theorem~\ref{transfer} applies.
\end{proof}

\smallskip\noindent\emph{A large single base.}
The binary expansion of $b=10^{100}$ has $333$ digits and $105$
ones, giving $g'_b=2200$ for three partitions. Take $p_b=7$,
$q_b=7^7$, $k=28q_b=23\,059\,204$, $n=k^2$ and
$M_b=4g'_b k=202\,920\,995\,200$. Since $M_b\le q_b^2$ and
$g'_b M_b\le n$, a simultaneous minimizer with $G_b(A)\ge2$
exists over any $K$ of degree $d>n$. At this size
\eqref{framegmin} rules out the two-partition construction.

\subsection{The range of bases for disjoint blocks}
Fix $n,k,K$ and $T>1$. Let $B_{\rm dis}$ be the largest $B$
for which one simultaneous minimizer over $K$ admits lists
satisfying \eqref{framecancel} with $M_b/(2g'_b k)\ge T$ for
all $2\le b\le B$. Here $g'_b$ counts the blocks at $b$.
All row sets must be disjoint, and likewise all column sets,
even across bases. Partitions and factorizations are arbitrary.
Set $B_{\rm dis}=1$ if no list exists at $b=2$.

\begin{theorem}[The endpoint for disjoint blocks]\label{manyoptimal}
Suppose $d>n$, $T>1$ and $Y=n/(kT)\to\infty$. Assume
$T \ell(Y)^7=o(k)$, allowing $T$ to vary. Then
\begin{equation}\label{manysharp}
      B_{\rm dis}\sim\frac{Y}{8\ell(Y)^2}
      \sim\frac{Y}{8}\left(\frac{\log\log Y}{\log Y}\right)^2 .
\end{equation}
Using \cite[Theorem 5.2]{Prajapati}, one has more precisely
\begin{equation}\label{radiusendpoint}
 B_{\rm dis}=\frac{Y}{2R(Y)^2}
                      \big(1+O(R(Y)^{-0.475})\big).
\end{equation}
In particular
\begin{equation}\label{secondendpoint}
 (\log Y)\sqrt{8B_{\rm dis}/Y}
       =\log\log Y-\log\log\log Y-\log2+o(1).
\end{equation}
All three assertions also hold if $T \ell(Y)^7=o(k)$ is replaced
by
\begin{equation}\label{cubicrange}
             \ell(Y)^4+T^2\ell(Y)^2=o(k).
\end{equation}
For $n=k^2$ it suffices that $k/T\to\infty$.
\end{theorem}

The lower bounds give one matrix with $G_b(A)\ge T$ throughout
the stated range and each entry generating $K$. The upper
bounds concern the guarantees of disjoint lists. For $n=k^2$
and $T=k^{1-\eps}$ with fixed $0<\eps<1$, the endpoint is
asymptotic to
\[
              \frac{k^\eps}{8\eps^2}
                    \left(\frac{\log\log k}{\log k}\right)^2 .
\]
For bounded $T$ the alternative \eqref{cubicrange} reduces the
sufficient growth condition to $\ell(Y)^4=o(k)$.

\begin{proof}
\emph{Cost.} Disjointness and the target imply
\begin{equation}\label{sumcost}
           n\ge\sum_{b=2}^B g'_b M_b
                  \ge 2kT\sum_{b=2}^B(g'_b)^2 .
\end{equation}
Lemma~\ref{arbitraryprice} gives $g'_b\ge(2-o(1))\ell(b)$.
Since $\ell$ is increasing and $\ell(\eta B)\sim\ell(B)$ for
fixed $0<\eta<1$, we have $\sum_{b=2}^B\ell(b)^2\sim B\ell(B)^2$.
Thus $Y\ge(8-o(1))B\ell(B)^2$ as $B\to\infty$.
Now $\ell(Y/\ell(Y)^2)\sim\ell(Y)$ gives the upper bound
in \eqref{manysharp}.

\smallskip\noindent\emph{Block sizes.}
Both constructions give $g'_b,t_b=O(\ell(b))$. Set
$M_b=\lceil2g'_b kT\rceil$. We check the local conditions of
\eqref{manyfinite} uniformly for $b\le Y$.

If $T\ell(Y)^7=o(k)$, Bertrand's postulate gives an odd prime
$p_b\ge2t_b+1$ with $p_b=O(\ell(b))$. For large $Y$ the
largest odd power $q_b$ of $p_b$ with $4p_b q_b\le k$ exists
and exceeds $k/(4p_b^3)$. Thus $M_b=O(kT\ell(Y))=o(q_b^2)$.

Under \eqref{cubicrange} take $X=(k/4)^{1/4}$ and a prime
$X/2<p\le X$ by Bertrand's postulate. Since $t_b=o(X)$
uniformly, we may take $p_b=p$ and $q_b=p^3$. Then
$4p_bq_b\le k$ and $M_b=O(kT\ell(Y))=o(k^{3/2})=o(q_b^2)$.

\smallskip\noindent\emph{The leading term.}
Use the elementary lists of Corollary~\ref{labelsharp}. For
$B=\lfloor(1-\eta)Y/(8\ell(Y)^2)\rfloor$ with $0<\eta<1$ fixed,
\[
       \sum_{b=2}^B g'_b M_b=(8+o(1))kT B \ell(B)^2<n .
\]
Rounding costs $O(B\ell(B))$. Apply Proposition~\ref{manytransfer}
and let $\eta\to0$. This proves \eqref{manysharp} independently
of \cite{Prajapati}. For $n=k^2$ the first growth condition
follows from $\ell(Y)^7=o(Y)$.

\smallskip\noindent\emph{The second term.}
Put $R=R(Y)\sim2\log Y/\log\log Y$. For $Y/(\log Y)^4\le b\le Y$
we have $R(b)=R+O(1)$ by \eqref{radius}, since
$\log(Y/b)\le4\log\log Y$ and $F'(R(b))\asymp\log\log Y$.
For $B\sim Y/(8\ell(Y)^2)$ the smaller bases account for a
fraction $O(\ell(Y)^2/(\log Y)^4)=O(1/R)$ of the terms.
Discard them in \eqref{sumcost} and use \eqref{labelradius} to get
\[
                B_{\rm dis}\le\frac{Y}{2R^2}(1+O(1/R)).
\]
Conversely, \eqref{denominatorlift} uses at most
$R+O(R^{0.525})$ labels for each $b\le Y$, so
\[
 \sum_{b=2}^B g'_b\lceil2g'_b kT\rceil
     \le 2kTBR^2\big(1+O(R^{-0.475})\big).
\]
The relative rounding error is $O(1/(kTR))$. Taking
$B=\lfloor(1-C R^{-0.475})Y/(2R^2)\rfloor$ with $C$ sufficiently
large proves \eqref{radiusendpoint}. Finally
\[
 (\log Y)\sqrt{8B_{\rm dis}/Y}
   =\frac{2\log Y}{R}\big(1+O(R^{-0.475})\big)
   =\log(R/4)+o(1).
\]
Substitute the asymptotic for $R$ to obtain \eqref{secondendpoint}.
\end{proof}

With the elementary construction alone the same calculation gives
\[
 D(Y)-\log4-o(1)
 \le(\log Y)\sqrt{8B_{\rm dis}/Y}
 \le D(Y)-\log2+o(1),\qquad
 D(Y)=\log\log Y-\log\log\log Y .
\]
Indeed, use the least sufficiently large $m$ with $P_m>Y$ at
every base. Then $2\log Y/m=\log(m/8)+o(1)=D(Y)-\log4+o(1)$
and each base costs $m\lceil2mkT\rceil$. The upper bound uses
only Lemma~\ref{arbitraryprice}.

With a fixed number of partitions the factor $(\log\log Y)^2$
disappears. For example, with at most three partitions and
$T\log(2Y)=o(k)$ the endpoint has order $Y/\log^2 Y$.
Use Corollary~\ref{labelsharp} with $p=7$ in
Proposition~\ref{manytransfer}. For the converse take $t=3$
in Lemma~\ref{arbitraryprice} and sum the costs.

\subsection{Varying targets}
By allocating different block sizes we can also retain the
order of \eqref{frameconsequence} at every fixed base.
\begin{corollary}\label{manyweighted}
For a finite nonempty set $\mathcal B$ prescribe targets $T_b>1$.
There is an absolute constant $C$ such that a single simultaneous
minimizer as above gives $G_b(A)\ge T_b$ for all $b\in\mathcal B$
whenever
\begin{equation}\label{manyprofile}
  C\sum_{b\in\mathcal B}T_b \ell(b)^2\le n/k,\qquad
  C\max_{b\in\mathcal B}T_b \ell(b)^7\le k,\qquad d>n .
\end{equation}
The second inequality may be relaxed to
\[
 C\max_{b\in\mathcal B}\min\{T_b \ell(b)^7,\ \ell(b)^4+T_b^2\ell(b)^2\}
         \le k .
\]
With three partitions the same assertion holds with the powers
$\ell(b)^2,\ell(b)^7$ replaced by $\log^2(2b),\log(2b)$ respectively.
\end{corollary}
\begin{proof}
Take $M_b=\lceil2g'_b kT_b\rceil$ as in the proof of
Theorem~\ref{manyoptimal}. The first inequality covers all
costs including rounding. With $g'_b,p_b=O(\ell(b))$ the
second ensures $k\ge4p_b^2$ and $M_b\le q_b^2$ for the largest
admissible odd power $q_b$. Where the second term in the
minimum is smaller, use the choice $q_b=p_b^3$ from that proof.
A sufficiently large absolute $C$ suffices in both cases.
For three partitions take $p_b=7$ and $g'_b=O(\log(2b))$.
\end{proof}

Let $n=k^2$ and let $(a_b)_{b\ge2}$ be positive and nonincreasing.
Disjoint lists can guarantee $ck a_b$ for some $c>0$ at every
fixed $b$ once $k$ is large enough in terms of $b$ if and only if
\begin{equation}\label{manysummable}
                       \sum_{b\ge2} a_b \ell(b)^2<\infty .
\end{equation}
Necessity follows from Lemma~\ref{arbitraryprice} on each
finite interval, as in \eqref{framesummable}. Conversely,
$a_b=O(1/b)$, so $\sup_b a_b\ell(b)^7<\infty$. Take $c$ small
enough for \eqref{manyprofile} on the finite set $ck a_b\ge2$.

For example, take $a_b=(b\log^4(2b))^{-1}$. Prescribe $ck a_b$
where it is at least two, and prescribe two for
$b\le c'k/\ell(k)^2$. Where the ranges overlap take the larger
target. For sufficiently small absolute $c,c'$, each family
uses at most half the available size. Thus \eqref{manyprofile}
gives one matrix with $G_b(A)\gg_b k$ at every fixed base and
$G_b(A)\ge2$ throughout the indicated range.

\subsection{Recurrences in explicit directions}\label{directionsbasis}
We can prescribe directions before choosing the matrix or the
base. For $0\ne v\in\R^n$ write
$r(v)=\dim_\Q\Span_\Q\{v_1,\ldots,v_n\}$.

\smallskip\noindent\emph{Reduction to a coordinate subspace.}
We record an observation used here and in Section~\ref{robustsec}.
For a prime $P$ let $w$ extend the $P$-adic valuation to
$\overline{\Q}$, with $w(P)=1$. Suppose $a_j\in\overline{\Q}^\times$
have pairwise distinct valuations modulo $\Z$. For any rational
matrix $Y$ of full row rank, the row space of
$Y\operatorname{diag}(a_j)$ over $\overline{\Q}$ has a basis
with entries in the valuation ring whose reductions are distinct
coordinate vectors.

Indeed, in the first row $y$ of $Y$ choose the unique index
minimizing $w(y_j)+w(a_j)$ over $y_j\ne0$. Eliminate that
column from the remaining rows over $\Q$ and repeat. The pivot
indices are distinct. After scaling the columns by $a_j$, divide
each row by its scaled pivot. All other entries in that row
have positive valuation, as required.

\begin{corollary}\label{directions6final}
Take equal prefix lengths $N$ and a matrix from
Theorem~\ref{transfer}. For any of its bases $b$ put
$\beta_b=M_b/g_b$. For both linear and affine prediction,
uniformly in nonzero real directions,
\begin{equation}\label{directionrank6}
 \frac{L_b^*(v)}{N}\ge
 \max\left\{\frac{k}{n},
        \frac{\beta_b-n+r(v)}{2r(v)}\right\}-o(1).
\end{equation}
There is an explicit basis of $\R^n$, defined over a number
field of degree $n$ and depending only on $n$, such that every
nonzero real combination $v$ of at most $s$ of its vectors
satisfies $r(v)\ge n-s+1$ and
\begin{equation}\label{sparselower6}
 \frac{L_b^*(v)}N\ge
 \max\left\{\frac{k}{n},\frac{\beta_b-s+1}{2(n-s+1)}\right\}
          -o(1)\qquad(1\le s\le n).
\end{equation}
For each individual basis vector the order equals
$L_b^*(\mathrm{all})$ exactly, for every $N$. The degree $n$ is
least possible for the inequalities $r(v)\ge n-s+1$.
\end{corollary}
\begin{proof}
For a fixed prefix the directions of order at most $h$, together
with zero, form a rational subspace. Indeed, shift shorter
relations to order $h$ and project the resulting integer linear
system, including the unknown constant in the affine case.
The rational relations among the coordinates of $v$ cut out
the smallest rational subspace containing $v$, of dimension
$r(v)$. Thus $r(v)$ independent directions have order at most
$L_b^*(v)$. If $r(v)=n$, this gives equality with the common
order.

Complete these directions to a basis. The translate count in
Corollary~\ref{gapdirections} and \eqref{gapdigits} give, for
$m=\lfloor N/2\rfloor$,
\[
 \beta_b m-o(N)\le\rank H_{m,m}(A;b)
 \le r(v)L_b^*(v)+(n-r(v))m+n.
\]
Together with \eqref{band} this proves \eqref{directionrank6}.

Take a prime $P>2n$, let $z=P^{1/n}>0$ and use the columns of
\[
 V=\operatorname{diag}(1,z,\ldots,z^{n-1})C,\qquad
 C_{ij}=\frac{1}{i+j}\quad(1\le i,j\le n).
\]
By Eisenstein's criterion $[\Q(z):\Q]=n$. Every square minor
of $C$ is a $P$-adic unit by the Cauchy determinant formula
\cite[(2.7)]{Cauchy}, since all denominators and nonzero
differences of the parameters are units.

Fix $s$ columns $J$ and a rational $s\times n$ matrix $Y$ of
rank $s$. Since $w(z^{j-1})=(j-1)/n$, the reduction above gives
invertible row operations after which $YV_{*,J}$ reduces to an
$s\times s$ submatrix of $C$. Thus $YV_{*,J}$ is nonsingular,
also in the given real embedding. If a nonzero vector in the
span of these columns had $r(v)\le n-s$, then $s$ independent
rational relations among its coordinates would give such a $Y$
with $Yv=0$, a contradiction. Since $\beta_b\le n$,
\eqref{directionrank6} now gives \eqref{sparselower6}.
Finally, $s=1$ forces the $n$ coordinates of each basis vector
to be rationally independent, proving the degree lower bound.
\end{proof}

In Theorem~\ref{framemain}, $\beta_b\ge2k\gamma_b$. For
$s\le k\gamma_b$, \eqref{sparselower6} thus gives at least
$k\gamma_b/(2n)-o(1)$. The same directions work for every
matrix, base and length under consideration. Their coordinates
need not lie in~$K$.

\section{Rational changes of coordinates}\label{robustsec}

Theorem~\ref{transfer} controls the exponents in the original
coordinates. We now preserve them under all rational changes
of coordinates by scaling the rows and columns by powers of a
single algebraic number. Prescribing its field and prescribing
only its degree lead to different bounds.

\subsection{The least rank after compression and translation}
For a rational $s$ by $r$ matrix $C$ of rank $k\ge1$ define
\[
 \mu_C(p,q)=\min_{|J|=p,\,|I|=q}\rank C_{I,J},\qquad
 \Lambda(C)=\max\left\{1,
     \max_{p,q>0}\frac{q(p-\mu_C(p,q))}{p\,\mu_C(p,q)}\right\}.
\]
Here $0\le p\le r$, $0\le q\le s$, empty rectangles have rank
zero and a zero denominator gives infinity.

\begin{proposition}\label{weightprofile}
Put $A_{ij}=cC_{ij}z^{r+i-j}$ with $c\in\Q^\times$.
\begin{enumerate}
\item If $z$ is real algebraic of degree $d>k(r+s-k)$, then
\begin{equation}\label{robusttest}
                    \rho_A(p,q)=\mu_C(p,q).
\end{equation}
\item Suppose $C$ has no zero entries. Choose a prime $P$ for
which all nonzero minors of $C$ and the scalar $c$ are $P$-adic
units. For $d\ge r+s$ and a positive integer $a$, let
$z=P^{1/d}+aP$. Then
\begin{equation}\label{reducedtest}
 \min_{0\le t\le\min(p,q)}\{t+\mu_C(p-t,q-t)\}
        \le \rho_A(p,q)\le\mu_C(p,q).
\end{equation}
\end{enumerate}
In both cases
\begin{align}
 \Psi_A(h,m)&=\min_{p,q}
 \{h(r-p)+m(s-q)+(h+m)\mu_C(p,q)\},\label{coordinatecost}\\
 \omega^\times(A)&=\Omega_{\rm rat}(A)=\Lambda(C).
                                                   \label{weightomega}
\end{align}
The analogous assertions hold for $A^{\mathsf T}$ and $C^{\mathsf T}$.
\end{proposition}
\begin{proof}
Diagonal scaling preserves all coordinate ranks, so coordinate
tests with $T=0$ give $\rho_A(p,q)\le\mu_C(p,q)$.

\smallskip\noindent\emph{Prescribed field.}
For the reverse inequality in part~1 fix $X,Y,T$ in the
definition of $\rho_A(p,q)$. We use the argument of
Proposition~\ref{allcompressions} in reverse column order.
By rational changes of basis, with $T$ transformed accordingly,
give the rows of $Y$ distinct
\emph{last} pivots $i$ and the columns of $X$ distinct
\emph{first} pivots $j$, all normalized to one. Replace $z$
by $Z$. The corresponding entry equals $cC_{ij}Z^{r+i-j}$
plus terms of lower degree, including the translation since
$r+i-j\ge1$.

If the pivot rectangle of $C$ has rank zero, we are done.
Otherwise take a largest nonsingular minor $C_{I,J}$ there,
of order $l$. The corresponding test minor has coefficient
$\pm c^l\det C_{I,J}$ at degree
\[
 lr+\sum_{i\in I}i-\sum_{j\in J}j
          \le l(r+s-l)\le k(r+s-k).
\]
Indeed every permutation gives the same sum of degree bounds.
The polynomial remains nonzero at $z$, proving \eqref{robusttest}
since $l\ge\mu_C(p,q)$.

\smallskip\noindent\emph{Choice of field.}
For part~2 take a triple $X,Y,T$ attaining $\rho=\rho_A(p,q)$
and form $W$ as in \eqref{graphpresentation}. We compute the
dimensions over $\overline{\Q}$. Scale input axis $j$ by
$z^{r-j}$ and output axis $i$ by $z^{-i}$. This sends
$\operatorname{graph}A$ to $\operatorname{graph}(cC)$.
With $w$ as in Section~\ref{directionsbasis}, we have $w(z)=1/d$.
The exponents run from $-s$ to $r-1$, so the valuations of the
multipliers are distinct modulo $\Z$.

The scaled $W$ thus has a basis reducing to a coordinate basis
of a plane $E_J\oplus F_{I^c}$ over the residue field.
The input projection cannot gain rank on reduction, and the
plane has dimension $p+s-q$. Hence
\[
 |J|=p-t,\qquad |I|=q-t,\qquad 0\le t\le\min(p,q).
\]
The graph of $cC$ also retains its dimension on reduction.
Concatenating the two bases shows that their intersection
dimension can only increase. The rank $\eta$ of $C_{I,J}$ is
unchanged modulo $P$ by the choice of $P$. Thus
\[
       p-\rho\le |J|-\eta=p-t-\eta ,
\]
which proves \eqref{reducedtest}.

\smallskip\noindent\emph{The two formulas.}
In either case, for each $p,q$ there is a $t$ as in
\eqref{reducedtest} with $\rho_A(p,q)\ge t+\mu_C(p-t,q-t)$.
In \eqref{psiprofile} the cost at $p,q$ is therefore at least
the cost on the right of \eqref{coordinatecost} at $p-t,q-t$.
The reverse inequality follows from $\rho_A\le\mu_C$.

For the exponent, take $I,J$ attaining $\mu_C(p,q)$ and use
$W=E_J\oplus F_{I^c}$ in \eqref{BSform}. Together with the
ambient test this gives $\omega^\times(A)\ge\Lambda(C)$.
Assume $\lambda=\Lambda(C)<\infty$. For $p,q>0$ put
$\rho=\rho_A(p,q)$ and $\eta=\mu_C(p-t,q-t)$ with $t$ as above.
Then
\[
 q(p-\rho)\le(q-t)(p-t-\eta)+t(p-t)
          \le\lambda(p-t)\eta+t(p-t)\le\lambda p\rho .
\]
The first summand vanishes for an empty rectangle. Now
\eqref{omegaprofile} gives $\Omega_{\rm rat}(A)\le\lambda$.
Transposition interchanges $p,q$ in both minimum ranks,
so the same argument applies to $A^{\mathsf T}$.
\end{proof}

When all minors of $C$ of orders at most $k$ are nonzero,
\eqref{reducedtest} implies \eqref{robusttest}, since
$t+\min(p-t,q-t,k)\ge\min(p,q,k)$. In particular, using the
coefficient matrix of Proposition~\ref{allcompressions}, we can
realize \eqref{shifted} over a suitable field of each degree
$d\ge r+s$.

\smallskip\noindent\emph{A strict inequality in degree six.}
In general the exponents in \eqref{weightomega} can agree even
when \eqref{robusttest} fails. Take a prime $P>61$, put
$u=aP$ for a positive integer $a$, and let $z=u+P^{1/6}$. Set
\[
 C=\begin{pmatrix}61&8&1\\4&1&1\\1&1&1\end{pmatrix},\qquad
 S=\begin{pmatrix}
 42u^3+3P/u^3&105u^2&42u\\
 3u^4&7u^3&0\\
 0&0&0
 \end{pmatrix}.
\]
Here $\det C=-21$ and all nonzero minors are $P$-adic units.
Since $C$ is invertible and has no zero entries, $\Lambda(C)=1$.
For $B(Z)_{ij}=C_{ij}Z^{3+i-j}$, expansion gives
\[
         \det(B(Z)+S)=-21Z^3\bigl((Z-u)^6-P\bigr).
\]
At $Z=z$ this vanishes, while the bottom right minor of order
two equals $7u^3z^3$. Take $A=cB(z)$ with $c$ a positive rational
$P$-adic unit small enough that all entries lie in $(0,1)$.
With $T=-cS$ we have $\rank(A-T)=2$. On the other hand,
\eqref{weightomega} and \eqref{omegaprofile} give \eqref{Q},
so $\rho_A(3,3)\ge3/2$. Integrality now gives
\[
 \omega^\times(A)=\Omega_{\rm rat}(A)=1,\qquad
                  \rho_A(3,3)=2<3=\mu_C(3,3).
\]

\subsection{Preserving the cancellations}
Since $r+i-j$ is constant along diagonals, both constructions
in Proposition~\ref{weightprofile} preserve the identities of
Theorem~\ref{transfer}.

\begin{corollary}\label{robust}
The matrices in Theorems~\ref{transfer} and~\ref{framemain}
and those giving the lower bounds in Theorem~\ref{manyoptimal}
can be chosen to satisfy
\begin{equation}\label{spancondition}
       \dim_\Q\Span_\Q\{1,A_{ij}:1\le i,j\le n\}=2n
\end{equation}
and, for all $X_0,Y_0\in\operatorname{GL}_n(\Q)$ and
$T_0\in\Q^{n\times n}$,
\[
 \omega^\times(B)=\omega^\times(B^{\mathsf T})=(n-k)/k,
               \qquad B=Y_0AX_0-T_0 .
\]
These conclusions hold in each of the following cases.
\begin{enumerate}
\item The field $K\subset\R$ is prescribed, of degree $d>k(2n-k)$.
\item The degree $d\ge2n$ is prescribed and the field $K\subset\R$
may be chosen.
\end{enumerate}
The degree bound in part~2 is optimal under \eqref{spancondition}.
The digit estimates concern the original matrix $A$.
\end{corollary}
\begin{proof}
Before applying the multipliers in \eqref{family}, choose a
positive rational $C$ satisfying the minor conditions of
Lemma~\ref{mixedminors}. Rational tuples are dense in the real
open set, and one can enumerate them and check finitely many
minors. Put $\lambda=(n-k)/k$. In either orientation, every
rectangle of $p$ columns and $q$ rows has a nonzero minor of
order at least $pq/(q+\lambda p)$ by Lemma~\ref{balancegap}
and \eqref{frameell}. The full rectangle has rank $k$, so
$\Lambda(C)=\Lambda(C^{\mathsf T})=\lambda$.

Order the rows and columns in matching consecutive blocks with
extra indices last. In part~1 choose $z>0$ in $K$ as in
Proposition~\ref{allcompressions}, so that each $z^j$ with
$1\le j\le2n-1$ generates $K$. In part~2 choose a prime $P$
for which every nonzero minor of $C$ is a $P$-adic unit. Set
$z=P+P^{1/d}$ and $K=\Q(z)$. This field has degree $d$ by
Eisenstein's criterion. Every other conjugate $P+\zeta P^{1/d}$
with $\zeta^d=1$, $\zeta\ne1$, has strictly smaller absolute
value. Thus only the identity embedding fixes $z^j$ for $j\ge1$,
so $\Q(z^j)=K$.

In both cases put $A_{ij}=cC_{ij}z^{n+i-j}$ with $c>0$ rational
and sufficiently small, taking $c$ to be a $P$-adic unit in
part~2. Every entry generates $K$. In each diagonal block
$i-j=x-y$ in local indices. Thus $cz^{n+x-y}$ is common to all
labels, preserving the cancellations and shifts. The entries
are nonzero rational multiples of the powers $z^j$, and every
$j$ from $1$ to $2n-1$ occurs. Since $d\ge2n$ in both cases,
these powers together with $1$ are independent. This proves
\eqref{spancondition}, which itself forces $d\ge2n$.

Proposition~\ref{weightprofile} bounds both exponents from above.
The graph of $-T_0$ in \eqref{BSform} with all inputs and outputs
gives the lower bound $\lambda$ since $\rank(Y_0AX_0)=k$.
Transpose for the other bound. Apply Corollary~\ref{rectangular}
to $A$.
\end{proof}

\subsection{Further questions}
For $k<\sqrt n$, can $G_b(A)/k$ be arbitrarily large among
simultaneous minimizers with $d>n$? Can one such matrix satisfy
$G_b(A)>1$ in every integer base?

Even the case $n=5$, $k=2$ is unresolved by our method.
For a given base $b$, can a matrix over a field of degree
greater than five attain both minimum exponents $3/2$ and satisfy
\[
                 \liminf_{N\to\infty}
                     \frac{\rank H_{N,N}(A;b)}{N}>4\,?
\]

\ifdefined\IncludeHammingAppendix
  \input{hamming_appendix.tex}
\fi

\end{document}